\documentclass[10pt,a4paper]{amsart}
    \usepackage[T1]{fontenc}
    \usepackage{lmodern}
    \usepackage[expansion=false]{microtype}
    \usepackage{needspace}
    \usepackage{amsmath,amssymb,amsthm,mathtools}
    \usepackage[margin=26mm]{geometry}
    \usepackage{enumitem}
    \usepackage{secdot}
    \sectiondot{subsection}
    \usepackage{xcolor}
    \usepackage{tikz}
    \usepackage[hidelinks]{hyperref}

    \setlist[enumerate]{itemsep=3pt,topsep=5pt}
    \numberwithin{equation}{section}
    \newtheorem{maintheorem}{Theorem}
    
    \newtheorem{theorem}{Theorem}[section]
    \newtheorem{proposition}[theorem]{Proposition}
    \newtheorem{corollary}[theorem]{Corollary}
    \newtheoremstyle{lemma}
    {11pt plus 2pt minus 1pt}{11pt plus 2pt minus 1pt}
    {\itshape}{}{\normalfont\fontseries{b}\selectfont}{.}{.5em}{}
    \theoremstyle{lemma}
    \newtheorem{lemma}[theorem]{Lemma}
    \theoremstyle{definition}
    \newtheorem*{definition}{Definition}
    \newtheorem{numbereddefinition}[theorem]{Definition}
    \newtheorem{example}[theorem]{Example}
    \theoremstyle{remark}
    \newtheorem{remark}[theorem]{Remark}

    \DeclareMathOperator{\Aut}{Aut}
    \DeclareMathOperator{\Bl}{Bl}
    
    \DeclareMathOperator{\Ext}{Ext}
    \DeclareMathOperator{\Fac}{Fac}
    \DeclareMathOperator{\Filt}{Filt}
    \DeclareMathOperator{\Hom}{Hom}
    \DeclareMathOperator{\Ind}{Ind}
    \DeclareMathOperator{\Irr}{Irr}
    \DeclareMathOperator{\Out}{Out}
    \DeclareMathOperator{\rad}{rad}
    \DeclareMathOperator{\soc}{soc}
    \DeclareMathOperator{\Syl}{Syl}
    \DeclareMathOperator{\tors}{tors}
    \newcommand{\st}{\mathrm{s}\tau\text{-}\mathrm{tilt}}
    \newcommand{\Pc}{\mathcal P}
    \newcommand{\two}{\mathbf 2}
    \newcommand{\F}{\mathbb F}
    \newcommand{\Z}{\mathbb Z}
    \newcommand{\ones}{\mathbf 1}
    \newcommand{\mset}[1]{\{\!\{#1\}\!\}}

    \tikzset{
    	hasse diagram/.style={baseline=(current bounding box.north), y=8.5mm},
    	hasse vertex/.style={draw=black!50, fill=white, rounded corners=1pt,
    		inner sep=1.4pt, minimum width=6.4mm, minimum height=4.5mm,
    		font=\footnotesize},
    	hasse cover/.style={draw=black!75, line width=.4pt},
    	hasse defect cover/.style={draw=blue!55!black, line width=.45pt,
    		dash pattern=on 2pt off 1.5pt}
    }

    \hypersetup{
        pdftitle={Recognizing cyclic Sylow subgroups from support \unichar{"03C4}-tilting posets of group algebras},
        pdfauthor={Zelin Sun, Zhen Zhang},
        pdfkeywords={Support \unichar{"03C4}-tilting posets, group algebras, principal blocks, cyclic Sylow subgroups}
    }

    \title[Recognizing cyclic Sylow subgroups]{Recognizing cyclic Sylow subgroups from\\support \(\tau\)-tilting posets of group algebras}
    \author{Zelin Sun}
    \address[Zelin Sun]{Faculty of Arts and Sciences, Beijing Normal University, Zhuhai 519087, P.R. China}
    \email{sunzelin@mail.bnu.edu.cn}
    \author{Zhen Zhang}
    \address[Zhen Zhang]{Faculty of Arts and Sciences, Beijing Normal University, Zhuhai 519087, P.R. China}
    \email{zhangzhen@bnu.edu.cn}
    \date{}

\begin{document}

    \begin{abstract}
    Let \(k\) be an algebraically closed field of characteristic \(p>0\).
    Let \(G\) be a finite \(p\)-perfect group.
    Suppose that the principal block of \(kG\) has the same support
    \(\tau\)-tilting poset as the path algebra of an oriented \(u\)-cycle
    truncated at length \(u\), with \(u\ge2\). We prove that the Sylow
    \(p\)-subgroups of \(G\) are cyclic and that the principal Brauer tree
    is a star with \(u\) edges. We characterize the groups for which the
    support \(\tau\)-tilting poset of \(kG\) is a product of these cycle
    posets and two-element chains, with at least one cycle poset.
    For \(p\)-solvable groups, we compute the factors from the action of
    \(G/O_{p'}(G)\) on the irreducible characters of \(O_{p'}(G)\).
    We classify the one- and two-factor realizations. The only
    non-\(p\)-solvable two-factor realization is \(A_5\) in characteristic \(5\).
    \end{abstract}
    \maketitle

    \section{Introduction}\label{sec:definitions}

    Let \(k\) be an algebraically closed field of characteristic \(p>0\),
    and let \(G\) be a finite group. A block of \(kG\) has finite
    representation type if and only if its defect groups are cyclic
    \cite{Erdmann}. For the principal block \(B_0(G)\), the defect groups
    are precisely the Sylow \(p\)-subgroups of \(G\). This raises the
    question of when the support \(\tau\)-tilting poset of \(B_0(G)\)
    determines whether these subgroups are cyclic.

    For a finite-dimensional \(k\)-algebra \(A\), write \(\st(A)\) for
    the poset of isomorphism classes of basic support \(\tau\)-tilting
    \(A\)-modules. Adachi, Iyama, and Reiten identify \(\st(A)\) with
    the poset of functorially finite torsion classes in
    \(\operatorname{mod} A\), ordered by inclusion \cite{AIR}.
    For group algebras, Hiramae and Kozakai characterize
    \(\tau\)-tilting finiteness for semidirect products of abelian
    \(p\)-groups by abelian \(p'\)-groups in terms of the
    \(p\)-hyperfocal subgroup \cite{HiramaeKozakai}. A result of Aihara
    and Sakurai relates the shape of the poset directly to the structure
    of the group \cite{AiharaSakurai}. Precisely, for a finite \(p\)-perfect group $G$, the Hasse diagram of
    \(\st(kG)\) is a hexagon if and only if \(p\) is odd and \(G\) is
    dihedral of order \(2p^n\) for some \(n\ge1\).
\(G\) is called \(p\)-perfect if \(G\) does not have a quotient of order \(p\).

    The hexagon belongs to a family of posets arising from cyclic
    Nakayama algebras. For \(d\ge2\), let \(Q_d\) be the oriented
    \(d\)-cycle and let \(J_d\) be its arrow ideal. Set
    \[
      \Pc_d=\st(kQ_d/J_d^d)\quad(d\ge2),
      \qquad
      \Pc_1=\st(k)=\two,
    \]
    where \(\two\) denotes the two-element chain. The Hasse diagram of
    \(\Pc_2\) is the hexagon. Our principal-block criterion
    (Proposition~\ref{prop:cyclic}) states that if \(G\) is
    \(p\)-perfect, \(P\in\Syl_p(G)\), and \(u\ge2\), then
    \[
      \st(B_0(G))\cong\Pc_u
      \quad\Longrightarrow\quad
      P\text{ is nontrivial and cyclic}.
    \]
    In this case the Brauer tree of \(B_0(G)\) is a star with \(u\)
    edges, meaning that all \(u\) edges share a common endpoint.
    Already for \(u=2\), the criterion applies to groups with more
    than one block.

    The main step is to rule out a noncyclic Sylow \(p\)-subgroup.
    Kase recovers the loop-free part of the Gabriel quiver from
    \(\Pc_u\) and shows that the corner-space equalities are preserved under poset isomorphisms \cite{KaseI,KaseII}.

    Passing from the principal block to the whole group algebra gives
    the following characterization. Write \(\Bl_p(G)\) for the set of
    blocks of \(kG\) and \(\ell(B)\) for the number of isomorphism
    classes of simple \(B\)-modules. Double braces denote multisets,
    and products of posets carry the coordinatewise order.

    \newcommand{\ProductCriterion}{%
    Let \(G\) be a finite \(p\)-perfect group and let \(P\in\Syl_p(G)\).
    Let \(d_1,\ldots,d_s\) be positive integers with
    \(m=\max_i d_i\ge2\). The following are equivalent.
    \begin{enumerate}[label=\textup{(\roman*)}]
      \item \(\displaystyle \st(kG)\cong\prod_{i=1}^s\Pc_{d_i}\).
      \item \(P\) is nontrivial and cyclic,
            \[
              \mset{\ell(B)\mid B\in\Bl_p(G)}
              =\mset{d_1,\ldots,d_s},
            \]
            and the Brauer tree of every block \(B\) with
            \(\ell(B)\ge2\) is a star.
    \end{enumerate}
    When these conditions hold, \(p\) is odd and
    \[
      \st(B_0(G))\cong\Pc_m,\qquad
      m=\ell(B_0(G))=[N_G(P):C_G(P)],\qquad
      d_i\mid m\mid p-1\quad(1\le i\le s).
    \]
    }

    \Needspace{14\baselineskip}
    The following theorem is the main result of this paper.

    \begin{maintheorem}[Theorem~\ref{thm:product-body}]\label{thm:product}
    \ProductCriterion
    \end{maintheorem}

    For \(p\)-solvable groups, the factors admit a description in terms
    of ordinary characters. Set \(N=O_{p'}(G)\) and \(H=G/N\).
    The stabilizer of a representative determines the contribution of each
    \(H\)-orbit on \(\Irr(N)\). The orbit of the trivial character contributes
    the principal factor.

    \newcommand{\OrbitCriterion}{%
    Let \(G\) be a finite \(p\)-perfect, \(p\)-solvable group, and let
    \(d_1,\ldots,d_s\) be positive integers with \(m=\max_i d_i\ge2\).
    Put \(N=O_{p'}(G)\), \(H=G/N\), and \(\bar P=PN/N\) for
    \(P\in\Syl_p(G)\). Then \(\st(kG)\cong\prod_{i=1}^s\Pc_{d_i}\)
    if and only if the following two conditions hold.
    \begin{enumerate}[label=\textup{(\roman*)}]
      \item \(H=\bar P\rtimes C_m\), where \(\bar P\cong C_{p^n}\)
            for some \(n\ge1\) and \(C_m\) acts faithfully on \(\bar P\).
      \item For each \(H\)-orbit \(\omega\) on \(\Irr(N)\), let
            \(D_\omega\) be the stabilizer of a representative and set
            \(U_\omega=D_\omega\cap\bar P\) and
            \(e_\omega=[D_\omega:U_\omega]\). Form a multiset by taking
            one copy of \(e_\omega\) when \(U_\omega\ne1\) and
            \(e_\omega\) copies of \(1\) when \(U_\omega=1\).
            The resulting multiset is \(\mset{d_1,\ldots,d_s}\).
    \end{enumerate}
    When these conditions hold, the orbit of the trivial character of
    \(N\) contributes the principal factor \(\Pc_m\).
    }
    \begin{maintheorem}[Theorem~\ref{thm:orbit}]\label{thm:B}
    \OrbitCriterion
    \end{maintheorem}

    Section~\ref{sec:external} recalls the results on support
    \(\tau\)-tilting theory, modular representation theory, and group
    cohomology. In Section~\ref{sec:product}, we
    establish the principal-block criterion and use the block
    decomposition of \(kG\) to prove Theorem~\ref{thm:product}.
    Section~\ref{sec:orbit} gives the orbit formula for \(p\)-solvable
    groups. Section~\ref{sec:small-products} treats the one- and
    two-factor realizations and gives examples of their Hasse diagrams.
    The \hyperref[sec:classified-consequences]{appendix} completes the two-factor
    classification.
    \section{Preliminaries}\label{sec:external}

    Throughout the paper, \(k\) is an algebraically closed field of characteristic
    \(p>0\). All algebras and right modules are finite-dimensional over \(k\).
    For a \(k\)-algebra \(A\), we write \(Z(A)\) for its center.
    The Jacobson radical \(J=\rad A\) is the intersection of the
    maximal right ideals of \(A\). We write
    \(\operatorname{mod} A\) for the category of finite-dimensional right
    \(A\)-modules and \(\operatorname{proj} A\) for its full subcategory
    of projective modules.

    We write \(\underline{\operatorname{mod}} A\) for its stable module category,
    \(\underline{\Hom}_A(M,N)\) for the space of stable morphisms from
    \(M\) to \(N\), and \(\Omega\) for the syzygy functor. For \(M\in\operatorname{mod} A\),
    its radical is \(\rad M=MJ\), its top is \(M/\rad M\), and its
    socle \(\soc M\) is the sum of its simple submodules. For a simple
    \(A\)-module \(S\), we write \([M:S]\) for the multiplicity of \(S\)
    as a composition factor of \(M\). Let \(Q(A)\) be the Gabriel quiver of
    a basic algebra Morita equivalent to \(A\). The number of arrows from
    \(S\) to \(T\) is \(\dim_k\Ext^1_A(S,T)\). Deleting all loops gives
    the quiver \(Q^\circ(A)\). We multiply paths from left to right.

    We write \(\tau\text{-}\mathrm{tilt}(A)\) and \(\st(A)\) for the
    posets of isomorphism classes of basic \(\tau\)-tilting and basic
    support \(\tau\)-tilting \(A\)-modules, respectively.
    Let \(\tors(A)\) denote the lattice of torsion classes in
    \(\operatorname{mod} A\). We use \(\Fac M\) for the subcategory of quotients of finite direct sums of copies of \(M\).

    For a finite group \(G\), let \(\Syl_p(G)\) be the set of its Sylow
    \(p\)-subgroups. For \(H\le G\), we write \(N_G(H)\) and \(C_G(H)\)
    for the normalizer and centralizer of \(H\) in \(G\), respectively.
    For \(g\in G\), we set \(C_G(g)=C_G(\langle g\rangle)\).
    We write \(C_n\) for a cyclic group of order \(n\).

    For a block \(B\) of \(kG\), let \(b\) denote its block idempotent,
    so that \(B=kGb\). The principal block \(B_0(G)\) is the block
    containing the trivial \(kG\)-module \(k\).
    Let \(S_1,\ldots,S_{\ell(B)}\) represent the isomorphism classes of
    simple \(B\)-modules, and let \(P_i\) be the projective cover of
    \(S_i\). We write \(\varphi_i\) and \(\psi_i\) for the Brauer
    characters of \(S_i\) and \(P_i\), respectively, and
    \(C=([P_j:S_i])_{i,j}\) for the Cartan matrix of \(B\).
    For a \(p\)-subgroup \(Q\le G\), let \(\operatorname{Br}_Q\)
    denote the Brauer map. We write \((D,b_D)\) for a maximal
    \(B\)-Brauer pair.

    For a finite group \(G\), let \(\Irr(G)\) denote the set of ordinary
    irreducible characters, \(O_p(G)\) and \(O_{p'}(G)\) the \(p\)-core
    and \(p'\)-core, respectively, and \(|G|_p\) the \(p\)-part of
    \(|G|\). We write \(H^*(G,k)\) for the cohomology ring of \(G\)
    with trivial coefficients in \(k\) and \(\operatorname{res}^{G}_{H}\)
    for the restriction map to \(H\le G\). For a \(p\)-group \(P\),
    let \(J(P)\) denote its Thompson subgroup.

    We gather in this section the notation and external results from \(\tau\)-tilting theory, modular block theory, and group cohomology that will be used in the sequel.

    \subsection{Support \texorpdfstring{\(\tau\)}{tau}-tilting theory}

    Let \(A\) be a finite-dimensional \(k\)-algebra. We write \(\tau_A\)
    for the Auslander--Reiten translation.

    \begin{numbereddefinition}\label{def:support-tau-tilting}
    An \(A\)-module \(M\) is called \textbf{\(\boldsymbol{\tau}\)-tilting} if
    \(\Hom_A(M,\tau_A M)=0\) and the number of isomorphism classes of
    indecomposable direct summands of \(M\) equals the number of
    isomorphism classes of simple \(A\)-modules. An \(A\)-module \(M\) is called \textbf{support \(\boldsymbol{\tau}\)-tilting}
    if there exists an idempotent \(e\in A\) such that \(Me=0\) and \(M\),
    regarded as an \(A/AeA\)-module, is \(\tau\)-tilting over \(A/AeA\).
    \end{numbereddefinition}

    The algebra \(A\) is \emph{\(\tau\)-tilting finite} if \(\st(A)\) is finite.
    The partial order on \(\st(A)\) is
    defined by
    \[
      [M]\le [N]
      \quad\Longleftrightarrow\quad
      \Fac M\subseteq\Fac N,
    \]
    where \([M]\) denotes the isomorphism class of \(M\). A \emph{torsion class} in \(\operatorname{mod} A\) is a full subcategory closed under finite direct sums, quotients, and extensions. Note that the torsion classes form a lattice by inclusion.

    Let \(\mathcal X\) be a full subcategory of a category \(\mathcal C\).
    We say that \(\mathcal X\) is \emph{functorially finite} in
    \(\mathcal C\) if every object \(C\) of \(\mathcal C\) admits both
    a right and a left \(\mathcal X\)-approximation. A morphism
    \(f_C\colon X_C\to C\) with \(X_C\in\mathcal X\) is a
    \emph{right \(\mathcal X\)-approximation} of \(C\) if every morphism
    \(X\to C\) with \(X\in\mathcal X\) factors through \(f_C\).
    A morphism \(g_C\colon C\to X^C\) with \(X^C\in\mathcal X\) is a
    \emph{left \(\mathcal X\)-approximation} of \(C\) if every morphism
    \(C\to X\) with \(X\in\mathcal X\) factors through \(g_C\).

    Write \(\mathcal{K}_A=K^b(\operatorname{proj} A)\). A complex
    \(T\in\mathcal{K}_A\) is called \emph{two-term} if it is isomorphic
    to a complex concentrated in degrees \(-1\) and \(0\). It is called
    \emph{silting} if \(\operatorname{thick}(T)=\mathcal{K}_A\) and
    \(\Hom_{\mathcal{K}_A}(T,T[i])=0\) for all \(i>0\), where
    \(\operatorname{thick}(T)\) is the smallest full triangulated subcategory
    containing \(T\) and closed under direct summands. Note that a silting complex is
    called \emph{tilting} if the vanishing also holds for all \(i<0\).
    The partial order on the isomorphism classes of basic two-term
    silting complexes is given by
    \[
      [T]\le [U]
      \quad\Longleftrightarrow\quad
      \Hom_{\mathcal{K}_A}(U,T[1])=0.
    \]

    \begin{theorem}[{\cite[Theorem~2.7 and Corollary~3.9]{AIR}}]
    	\label{thm:air}
    	Let \(A\) be a finite-dimensional \(k\)-algebra. Then the assignment \(M\mapsto\Fac M\) identifies \(\st(A)\) with the poset of
    	functorially finite torsion classes in \(\operatorname{mod} A\) ordered by inclusion. In particular,
    	\(\st(A)\) is Morita invariant. Moreover, the poset of basic two-term silting
    	complexes over \(A\) is isomorphic to \(\st(A)\).
    \end{theorem}
    \begin{theorem}[{\cite[Theorem~3.8 and Proposition~3.9]{DIJ}}]
    	\label{thm:dij}
    	Let \(A\) be a \(\tau\)-tilting finite \(k\)-algebra. Then every torsion class in \(\operatorname{mod} A\) is functorially
    	finite.
    \end{theorem}
    \begin{lemma}
    	\label{lem:kase}
    	Let \(A\) and \(A'\) be basic algebras with isomorphic finite support
    	\(\tau\)-tilting posets. The induced bijection on atoms yields a quiver
    	isomorphism \(Q^\circ(A)\cong Q^\circ(A')\).
    	For corresponding pairs of distinct vertices \(i,j\) and \(i',j'\),
    	there exists an arrow \(\alpha:i\to j\) satisfying
    	\begin{equation}\label{eq:kaseinput}
    		(e_iAe_i)\alpha=e_iAe_j=\alpha(e_jAe_j)
    	\end{equation}
    	if and only if there exists a corresponding arrow in \(A'\)
    	satisfying the analogous equality.
    \end{lemma}
    \begin{proof}
    Fix a poset isomorphism \(\rho\colon\st(A)\to\st(A')\). Since \(A\) is
    \(\tau\)-tilting finite, the bijection on atoms induced by \(\rho\)
    gives the isomorphism \(Q^\circ(A)\cong Q^\circ(A')\) by
    Kase's quiver reconstruction result \cite[Corollary~3.9(1)]{KasePreprint}.

    By Theorems~\ref{thm:air} and~\ref{thm:dij}, \(\st(A)\cong\tors(A)\)
    is a lattice. For distinct vertices \(i,j\) joined by an arrow
    \(i\to j\), Kase's criterion \cite[Proposition~3.12(2)]{KasePreprint}
    therefore identifies the existence of an arrow satisfying
    \(\alpha A e_j=e_iAe_j=e_iA\alpha\) with the same condition at
    \(i',j'\) in \(A'\). Since \(\alpha=e_i\alpha e_j\), we have
    \(\alpha A e_j=\alpha(e_jAe_j)\) and \(e_iA\alpha=(e_iAe_i)\alpha\),
    giving exactly \eqref{eq:kaseinput}. If there is no arrow \(i\to j\),
    the quiver isomorphism shows that there is no arrow \(i'\to j'\) either.
    \end{proof}

    \begin{theorem}[{\cite[Theorem~11]{EJR}}]
    	\label{thm:central-reduction}
    	Let \(A\) be a finite-dimensional \(k\)-algebra and let \(I\) be an
    ideal of \(A\) generated by elements of \(Z(A)\cap\rad A\). Then \(\st(A)\cong\st(A/I)\).
    \end{theorem}

    \subsection{Blocks, Brauer trees, and Cartan matrices}

    An element of \(G\) is \(p\)-regular if its order is prime to \(p\).
    We denote the set of such elements by \(G_{p\text{-reg}}\).
    Fix an isomorphism \(\lambda\mapsto\widehat{\lambda}\) from the
    group of roots of unity of order prime to \(p\) in \(k\) to the
    corresponding group in \(\mathbb{C}\). For a \(kG\)-module \(M\),
    its Brauer character is the class function
    \(\varphi_M:G_{p\text{-reg}}\to\mathbb{C}\) given by
    \[
      \varphi_M(g)=\sum_{i=1}^{\dim_k M}\widehat{\lambda_i},
    \]
    where the \(\lambda_i\) are the eigenvalues of the action of \(g\)
    on \(M\), counted with multiplicity. The Brauer characters of
    simple \(kG\)-modules are the irreducible Brauer characters of \(G\).

    For a \(p\)-subgroup \(Q\le G\), let
    \((kG)^Q\) be the subalgebra fixed by conjugation by \(Q\). The
    \emph{Brauer map} \(\operatorname{Br}_Q\colon (kG)^Q\to kC_G(Q)\)
    retains the coefficients of the elements in \(C_G(Q)\).
    For a block \(B=kGb\), a pair \((Q,e)\) is a \emph{\(B\)-Brauer pair}
    if \(Q\) is a \(p\)-subgroup of \(G\) and \(e\) is a block idempotent
    of \(kC_G(Q)\) satisfying \(\operatorname{Br}_Q(b)e\ne 0\).

    \begin{numbereddefinition}
    \label{def:defect-group}
    A {\bf defect group} of a block \(B=kGb\) is a \(p\)-subgroup \(D\le G\)
    maximal under inclusion subject to \(\operatorname{Br}_D(b)\ne 0\).
    A \(B\)-Brauer pair \((D,b_D)\) with \(D\) a defect group of \(B\) is
    called a {\bf maximal \(B\)-Brauer pair}.
    \end{numbereddefinition}

    \begin{numbereddefinition}
    \label{def:inertial-quotient}
    Let \((D,b_D)\) be a maximal \(B\)-Brauer pair. The
    {\bf inertial quotient} of \(B\) is
    \[
      N_G(D,b_D)/(D C_G(D)),
    \]
    where \(N_G(D,b_D)\) is the stabilizer of \(b_D\) in \(N_G(D)\).
    Its order is the \emph{inertial index} of \(B\) \cite{Linckelmann}.
    \end{numbereddefinition}

    \begin{numbereddefinition}
    \label{def:brauer-tree}
    Let \(B\) be a block with nontrivial cyclic defect group \(D\).
    The {\bf Brauer tree} of \(B\) is a tree equipped with a cyclic
    ordering of the edges incident with each vertex. Its edges are
    labelled by the irreducible Brauer characters of \(B\). Each
    nonexceptional ordinary irreducible character of \(B\) labels a
    separate vertex, while all exceptional characters label a single
    vertex.

    For an ordinary irreducible character \(\chi\) of \(B\), let
    \(d_{\chi\varphi}\) be the coefficient of \(\varphi\) in the expansion
    of \(\chi|_{G_{p\text{-reg}}}\) in irreducible Brauer characters.
    The edge labelled by \(\varphi\) is incident with the vertex
    carrying \(\chi\) if and only if \(d_{\chi\varphi}\ne 0\).
    The exceptional vertex has multiplicity \((|D|-1)/\ell(B)\),
    and every other vertex has multiplicity one.
    \end{numbereddefinition}

    \begin{theorem}[{\cite{Dade,HissLux}, \cite[Vol.~II, Chapter~11]{Linckelmann}}]
    	\label{thm:cyclic-defect}
    	Let \(B\) be a block of \(kG\) with a nontrivial cyclic defect
    group \(D\), and let \((D,b_D)\) be a maximal \(B\)-Brauer pair.
    Then \(B\) is Morita equivalent to its Brauer tree algebra, and
    	\[
    	\ell(B)=[N_G(D,b_D):C_G(D)].
    	\]
    	For the principal block \(B_0(G)\), one may take \(D\in\Syl_p(G)\)
    and take \(b_D\) to be the principal block idempotent of \(kC_G(D)\).
    \end{theorem}

    \begin{lemma}[{\cite[Section~2]{GreenSchrollSnashall}}]
    	\label{lem:brauer-quiver}
    	Let \(T\) be a Brauer tree with at least two edges, and let \(A\)
    be its Brauer tree algebra. Then the vertices of the Gabriel quiver
    of \(A\) are indexed by the edges of \(T\). Each tree vertex
    	of valency at least two contributes an arrow from every incident edge to
    	its successor in the cyclic ordering. A leaf of multiplicity greater
    	than one contributes a loop on its incident edge, whereas a leaf of multiplicity
    	one contributes no arrow.
    \end{lemma}

    \begin{lemma}[{\cite[Corollary~3]{EJR}, \cite[Proposition~4.7(3)]{AAC}}]
    	\label{lem:multiplicities}
    	Let \(A\) and \(A'\) be Brauer graph algebras with the same underlying
    graph and cyclic orderings, and with possibly different vertex
    multiplicities. Then their posets of basic two-term tilting complexes
    are isomorphic. In particular, \(\st(A)\cong\st(A')\), since both
    algebras are symmetric and their two-term silting complexes are tilting.
    \end{lemma}

    \begin{theorem}[{\cite[Chapter~I]{Erdmann}}]
    	\label{thm:representation-type}
    	Let \(B\) be a block of \(kG\) with defect group \(D\). Then \(B\)
    has finite representation type if and only if \(D\) is cyclic.
    Moreover, if \(p\) is odd and \(D\) is noncyclic, then \(B\) is wild.
    \end{theorem}

    Recall that, for a simple module \(S\) in a block of positive defect,
    the \emph{heart} of its projective cover \(P(S)\) is the quotient
    \(\rad P(S)/\soc P(S)\).
    In the proof of Lemma~\ref{lem:density}, we use the following consequence
    of Kawata's criterion to deduce from a decomposable heart that an
    off-diagonal entry of the Cartan matrix equals \(1\).

    \begin{lemma}\label{lem:kawata}
    	Let \(B\) be a wild block of \(kG\). Assume that the projective cover of some
    simple \(B\)-module has a decomposable heart. Then there exist an integer
    	\(r\ge 2\) and \(r-1\) uniserial indecomposable projective \(B\)-modules
    	with pairwise nonisomorphic tops. Each projective module has composition length \(r+1\).
    Its top occurs twice as a composition factor. The remaining
    	\(r-1\) composition factors are pairwise nonisomorphic and distinct
    	from the top.
    \end{lemma}
    \begin{proof}
    The block \(B\) is symmetric. By Erdmann's theorem, each stable
    Auslander--Reiten component of \(B\) has tree class \(A_\infty\)
    \cite{ErdmannAR}. In such a component, a simple module lies on the rim
    if and only if the heart of its projective cover is indecomposable
    \cite[Introduction]{Kawata}. Thus some simple \(B\)-module lies off the
    rim. Choose one on row \(r\ge2\), with \(r\) minimal among all such
    simple modules. Kawata's criterion gives the stated projective modules
    and their composition factors \cite[Theorem~1.5]{Kawata}.
    The version in \cite[Theorem~3.2]{KL} is stated for arbitrary wild
    \(p\)-blocks.
    \end{proof}

    The next lemma relates inner products of irreducible Brauer characters
    to the inverse Cartan matrix. In Lemma~\ref{lem:density}, we use the
    diagonal entry corresponding to the trivial module in the principal
    block to compute the proportion of \(p\)-regular elements in \(G\),
    and hence the proportion of \(p\)-singular elements.
    \begin{lemma}
    \label{lem:brauer-orthogonality}
    Let \(B\) be a block of \(kG\) with simple modules \(S_i\) and
    corresponding projective covers \(P_i\). Write \(\varphi_i\) for the
    Brauer character of \(S_i\) and \(C=([P_j:S_i])_{i,j}\) for the Cartan
    matrix of \(B\). For class functions \(f,h\) on \(G_{p\text{-reg}}\), set
    \[
      \langle f,h\rangle_{p\text{-reg}}
      =\frac{1}{|G|}\sum_{g\in G_{p\text{-reg}}}
        f(g)\overline{h(g)}.
    \]
    Then
    \[
      \bigl(\langle\varphi_i,\varphi_j\rangle_{p\text{-reg}}\bigr)_{i,j}
      =C^{-1}.
    \]
    \end{lemma}

    \begin{proof}
    Let \(\psi_i\) be the Brauer character of \(P_i\).
    By Brauer row orthogonality \cite[Theorem~10.2.2]{Webb},
    \[
      \langle\psi_i,\varphi_j\rangle_{p\text{-reg}}=\delta_{ij}.
    \]
    Write \(C=(c_{ij})\) and
    \(M=(\langle\varphi_i,\varphi_j\rangle_{p\text{-reg}})_{i,j}\).
    By additivity of Brauer characters,
    \(\psi_i=\sum_{\ell}c_{\ell i}\varphi_{\ell}\). Hence
    \[
      (C^{\mathsf T}M)_{ij}
      =\sum_{\ell}c_{\ell i}
        \langle\varphi_{\ell},\varphi_j\rangle_{p\text{-reg}}
      =\langle\psi_i,\varphi_j\rangle_{p\text{-reg}}
      =\delta_{ij}.
    \]
    Since the Cartan matrix of a group algebra block is symmetric,
    \(C^{\mathsf T}M=I\) gives \(M=C^{-1}\).
    \end{proof}

    \subsection{Group cohomology and finite group theory}
    For a self-injective algebra \(A\), the stable module category
    \(\underline{\operatorname{mod}} A\) is triangulated with suspension
    \(\Omega^{-1}\), where \(\Omega M\) is the kernel of a projective cover
    of \(M\). By dimension shifting, for \(M,N\in\operatorname{mod} A\),
    \[
      \Ext_A^n(M,N)\cong\underline{\Hom}_A(\Omega^n M,N)
      \qquad(n\ge 1).
    \]
    In particular, since \(kG\) is symmetric and hence self-injective,
    \[
      H^n(G,k)\cong\Ext_{kG}^n(k,k)
      \cong\underline{\Hom}_{kG}(\Omega^n k,k)
      \qquad(n\ge 1).
    \]

    Let \(G\) be a finite group and fix \(P\in\Syl_p(G)\).
    We say that \(G\) is \emph{\(p\)-solvable} if each of its composition
    factors has either \(p\)-power order or order prime to \(p\).
    The \emph{Thompson subgroup} \(J(P)\) is generated by all abelian
    subgroups of \(P\) of maximal order. For \(Q\le P\) and \(g\in G\)
    with \(gQg^{-1}\le P\), write \(c_g\colon Q\to gQg^{-1}\) for the
    conjugation map \(x\mapsto gxg^{-1}\).

    \begin{numbereddefinition}
    \label{def:p-nilpotent}
    The group \(G\) is \textbf{\(p\)-nilpotent} if it has a normal Hall
    \(p'\)-subgroup, that is, a subgroup \(N\unlhd G\) such that
    \(p\nmid |N|\) and \([G:N]\) is a power of \(p\).
    \end{numbereddefinition}

    \begin{numbereddefinition}
    \label{def:strong-p-fusion}
    A subgroup \(L\le G\) containing \(P\) \textbf{controls strong
    \(p\)-fusion} in \(G\) if, for every \(Q\le P\) and \(g\in G\) with
    \(gQg^{-1}\le P\), there exists \(\ell\in L\) such that
    \(gxg^{-1}=\ell x\ell^{-1}\) for all \(x\in Q\).
    \end{numbereddefinition}

    \begin{numbereddefinition}
    \label{def:stable-elements}
    A class \(\xi\in H^*(P,k)\) is \textbf{stable} if
    \[
      \operatorname{res}^{P}_{Q}(\xi)
      =c_g^*\!\left(\operatorname{res}^{P}_{gQg^{-1}}(\xi)\right)
    \]
    for every \(Q\le P\) and \(g\in G\) with \(gQg^{-1}\le P\), where
    \(c_g^*\) is the map on cohomology induced by \(c_g\).
    \end{numbereddefinition}

    \begin{theorem}[{\cite[Theorem~XII.10.1]{CartanEilenberg}}]
    	\label{thm:stable-elements}
    	Let \(G\) be a finite group and let \(P\in\Syl_p(G)\). Then
    restriction to \(P\) identifies \(H^*(G,k)\) with
    	the subring of \(H^*(P,k)\) consisting of stable elements.
    	In particular, if \(L\ge P\) controls strong \(p\)-fusion in \(G\), then restriction
    	\(H^*(G,k)\to H^*(L,k)\) is an isomorphism.
    \end{theorem}

    \begin{theorem}[{\cite[Proposition~4.1]
      {BensonCarlsonRickard}}]
    \label{thm:triangulated-generation}
    Let \(G\) be a finite group. If the trivial module \(k\) generates
    \(\underline{\operatorname{mod}} B_0(G)\) as a triangulated category,
    then \(C_G(x)\) is \(p\)-nilpotent for every \(x\in G\) of order \(p\).
    \end{theorem}

    \begin{lemma}\label{lem:zj-fusion}
    Let \(G\) be a finite group, let \(p\) be an odd prime, and let
    \(P\in\Syl_p(G)\). Assume that \(C_G(x)\) is \(p\)-nilpotent
    for every nonidentity \(p\)-element \(x\in G\). Then
    \(N_G(Z(J(P)))\) controls strong \(p\)-fusion in \(G\).
    \end{lemma}

    \begin{proof}
    Let \(V=\F_p^2\) with its natural \(\mathrm{SL}_2(p)\)-action, and put
    \(Qd(p)=V\rtimes\mathrm{SL}_2(p)\). Following
    \cite[proof of Proposition~4.2]{KessarLinckelmann}, we exclude \(Qd(p)\)
    as a section of \(G\) to apply Glauberman's Theorem~B.
    Suppose that a subgroup \(L\le G\) admits a surjection \(\pi\colon L\to Qd(p)\).
    Put \(T=\pi^{-1}(V)\) and choose \(R\in\Syl_p(T)\).
    The quotient \(T/\ker\pi\cong V\) is a \(p\)-group, so \(\pi(R)=V\).
    The Frattini argument gives
    	\[
    	L=T N_L(R)=(\ker\pi)N_L(R),
    	\]
    	so the restriction of \(\pi\) to \(N_L(R)\) remains surjective. Replacing \(L\) by \(N_L(R)\), we may assume that \(R\unlhd L\).

    Choose \(\bar x\in\mathrm{SL}_2(p)\) of order \(p\). The involution
    \(\bar y=-I\) centralizes \(\bar x\). Put
    \(H=\pi^{-1}(\langle\bar x,\bar y\rangle)\) and
    \(H_0=\pi^{-1}(\langle\bar x\rangle)\). Choose \(U\in\Syl_p(H_0)\).
    Since \(H_0\unlhd H\), the Frattini argument gives \(H=H_0N_H(U)\).
    Thus some \(g\in N_H(U)\) has image outside \(\langle\bar x\rangle\).
    Its \(2\)-part \(y\) satisfies \(\pi(y)=\bar y\).
    Conjugation by \(y\) preserves the set of lifts of \(\bar x\) in \(U\).
    This set has odd size \(|U\cap\ker\pi|\). The \(2\)-group
    \(\langle y\rangle\) therefore fixes a lift \(x\).
    Thus \(x\) is a nonidentity \(p\)-element and \(xy=yx\).

    	By hypothesis, \(C_L(x)\le C_G(x)\) is \(p\)-nilpotent, and its normal \(p'\)-complement contains \(y\). Since this complement and \(C_R(x)\) are normal subgroups of \(C_L(x)\) of coprime orders, \(y\) centralizes \(C_R(x)\). Applying Thompson's \(A\times B\) lemma \cite[(24.2)]{Aschbacher} to the action of \(\langle y\rangle\times\langle x\rangle\) on \(R\), we deduce that \(y\) centralizes \(R\). This contradicts the action of \(\pi(y)=-I\) on \(\pi(R)=V\). Hence \(Qd(p)\) does not occur as a section of \(G\), and \cite[Theorem~B]{Glauberman} yields the desired strong \(p\)-fusion control.
    \end{proof}

    \begin{theorem}[{\cite{FeitThompson}}]
    	\label{thm:odd-order}
    	Let \(G\) be a finite group of odd order. Then \(G\) is solvable.
    \end{theorem}

    \begin{theorem}[{\cite[Theorem~4.2]{TongViet}}]
    \label{thm:two-real-brauer}
    Let \(p\) be an odd prime and let \(G\) be a finite group with
    \(O_p(G)=1\). If \(G\) has exactly two real-valued irreducible
    \(p\)-Brauer characters, then \(G\) has a normal Sylow \(2\)-subgroup.
    \end{theorem}

    \begin{lemma}\label{lem:averaging}
    	Let \(G\) be a finite group and let \(N\) be a normal \(p'\)-subgroup
    of \(G\). Then
    	\(B_0(G)\cong B_0(G/N)\), and inflation induces an isomorphism of graded algebras
    	\[
    	H^*(G/N,k)\cong H^*(G,k).
    	\]
    \end{lemma}
    \begin{proof}
    The element \(f_N=|N|^{-1}\sum_{x\in N}x\) is a central idempotent in \(kG\).
    The map \(gN\mapsto gf_N\) is well-defined and multiplicative. Images of
    distinct cosets have disjoint supports in the group basis. They span
    \(kGf_N\), so the map induces an algebra isomorphism \(k(G/N)\cong kGf_N\).
    The idempotent \(f_N\) acts as the identity on the trivial module. The
    isomorphism therefore identifies \(B_0(G/N)\) with \(B_0(G)\).

    Inflation identifies \(k(G/N)\)-modules with modules over the direct
    factor \(kGf_N\). Each projective \(kGf_N\)-module is also a projective
    \(kG\)-module. We can therefore use the same projective resolution of \(k\)
    over both algebras. This identifies the self-extension groups and preserves
    Yoneda products.
    \end{proof}
    \section{Cyclic Sylow subgroups and star-shaped Brauer trees}
    \label{sec:product}

    In this section,we mainly prove Theorem~\ref{thm:product-body}. It characterizes the groups
    that realize a prescribed product of the posets \(\Pc_d\) and
    identifies the factor belonging to the principal block.

    \begin{theorem}\label{thm:product-body}
    \ProductCriterion
    \end{theorem}

We first match the factors \(\Pc_{d_i}\) with the blocks of \(kG\) and
show that \(\st(B_0(G))\cong\Pc_u\) for some \(u\ge2\)
(Lemmas~\ref{lem:factors}--\ref{lem:principal}).
The main step is to deduce from \(\Pc_u\) that \(P\) is cyclic
(Proposition~\ref{prop:cyclic}). We recover the principal-block quiver
with its loops removed and the associated corner-space equalities
(Lemma~\ref{lem:cycle-quiver}), then use the Cartan matrix and group
cohomology to rule out noncyclic \(P\)
(Lemmas~\ref{lem:cycle-duality}--\ref{lem:cyclic-from-quiver}).
Finally, the Brauer trees determine the block posets, and the inertial
indices identify \(\Pc_m\) as the principal factor
(Lemmas~\ref{lem:star} and~\ref{lem:inertial}).

    \begin{lemma}
    \label{lem:factors}
    Let \(A\) be a finite-dimensional algebra and let
    \(d_1,\ldots,d_s\) be positive integers. Assume that
    \[
      \st(A)\cong\prod_{i=1}^s\Pc_{d_i}.
    \]
    Then the blocks of \(A\) correspond bijectively to the displayed
    factors. The block corresponding to \(\Pc_{d_i}\) has \(d_i\)
    isomorphism classes of simple modules and a support \(\tau\)-tilting
    poset isomorphic to \(\Pc_{d_i}\).
    \end{lemma}
    \begin{proof}
    Write \(A=\prod_b A_b\) for the block decomposition. A torsion class
    contains every block component of each of its modules, since each
    component is a quotient. Closure under finite direct sums then recovers
    the torsion class from its components. A torsion class has the form
    \(\Fac M\) exactly when each component has this form. In one direction,
    take the block components of \(M\). In the other, take the direct sum of
    the modules for the individual blocks. Theorem~\ref{thm:air} gives
    	\begin{equation}\label{eq:product}
    		\st(A)\cong\prod_b\st(A_b).
    	\end{equation}

    Compare \(A\) with the direct product of the algebras defining the
    \(\Pc_{d_i}\). The cycle algebras are representation-finite Nakayama
    algebras, so both support \(\tau\)-tilting posets are finite.
    Theorems~\ref{thm:air} and~\ref{thm:dij} identify them with the respective
    torsion lattices. Every nonzero torsion class contains a simple module.
    Thus the atoms are the classes \(\Filt(\{S\})\) for simple modules \(S\).
    For any set \(\mathcal X\) of simple modules, the join of their atoms is
    \(\Filt(\mathcal X)\). Its objects are precisely the modules with all
    composition factors in \(\mathcal X\).

    By Lemma~\ref{lem:kase}, the bijection on atoms induces an isomorphism of
    the quivers with their loops removed. The connected components correspond
    to blocks. For a single block, the interval below the join of its atoms
    is its torsion lattice. In the comparison algebra, the component for
    \(d_i\) has \(d_i\) vertices and interval \(\Pc_{d_i}\).
    The corresponding block of \(A\) therefore has the asserted number
    of simple modules and the asserted support \(\tau\)-tilting poset.
    \end{proof}

    \begin{lemma}
    \label{lem:no-loop}
    Let \(G\) be a finite \(p\)-perfect group. Then the vertex
    corresponding to the trivial simple module has no loop in \(Q(kG)\).
    The same holds for the trivial simple module of every quotient of
    \(G\). Moreover, the absence of outgoing arrows at the trivial
    vertex of \(Q(kG)\) implies that \(p\nmid |G|\).
    \end{lemma}
    \begin{proof}
    The action of \(G\) on \(k\) is trivial. Thus the \(1\)-cocycles are the
    group homomorphisms from \(G\) to the additive group \(k^+\), and every
    \(1\)-coboundary vanishes. It follows that
    	\[
    		\Ext^1_{kG}(k,k)\cong H^1(G,k)\cong \Hom_{\mathrm{Grp}}(G,k^+).
    	\]
    The image of a nonzero homomorphism \(G\to k^+\) is a nonzero finite
    \(\F_p\)-vector space. Composing with a linear quotient of dimension one
    would give a surjection \(G\twoheadrightarrow C_p\). This contradicts
    \(p\)-perfectness. Thus \(\Ext^1_{kG}(k,k)=0\), and the trivial vertex
    has no loop. Every quotient of \(G\) is also \(p\)-perfect, since a
    surjection \(G/N\twoheadrightarrow C_p\) would induce one from \(G\).
    The same conclusion holds for each quotient.

    Suppose that no arrow starts at the trivial vertex. Put \(A=kG\) and
    \(J=\rad A\). The projective cover \(P_0\twoheadrightarrow k\) has kernel
    \(P_0J\). For each simple right \(A\)-module \(S\), we have \(SJ=0\).
    Every homomorphism \(P_0\to S\) therefore vanishes on \(P_0J\).
    Applying \(\Hom_A(-,S)\) to the short exact sequence of the projective
    cover gives
    	\[
    		\Ext^1_A(k,S)
    		\cong \Hom_A(P_0J,S)
    		\cong \Hom_A(P_0J/P_0J^2,S).
    	\]
    By hypothesis, \(\Ext^1_A(k,S)=0\) for every simple \(A\)-module \(S\).
    Thus \(P_0J/P_0J^2\) has no simple quotient and must be zero.
    It follows that \(P_0J=P_0J^2\). Nilpotence of \(J\) gives \(P_0J=0\).
    Hence \(k\cong P_0\) is a projective \(kG\)-module.

    Let \(P\in\Syl_p(G)\). Since \(kG\) is free as a right \(kP\)-module,
    the restriction of \(k\) is a projective \(kP\)-module. It is free
    because \(kP\) is local. Its dimension is one, so \(|P|\mid1\).
    Hence \(P=1\) and \(p\nmid |G|\).
    \end{proof}

    \begin{lemma}
    \label{lem:principal}
    Let \(G\) be a finite \(p\)-perfect group and let
    \(d_1,\ldots,d_s\) be positive integers with \(\max_i d_i\ge2\).
    Assume that \(\st(kG)\cong\prod_{i=1}^s\Pc_{d_i}\). Then \(p\mid |G|\)
    and \(\st(B_0(G))\cong\Pc_u\) for some \(u\ge2\).
    \end{lemma}
    \begin{proof}
    By Lemma~\ref{lem:factors}, the factor \(\Pc_{d_i}\) corresponds to a
    block with \(d_i\) isomorphism classes of simple modules. Some \(d_i\)
    is at least two. If \(p\nmid |G|\), then Maschke's theorem makes \(kG\)
    semisimple. Each block would then have only one simple module up to
    isomorphism. Thus \(p\mid |G|\).

    By the same lemma, \(\st(B_0(G))\cong\Pc_u\) for some factor
    \(\Pc_u\), where \(u=\ell(B_0(G))\). Suppose that \(u=1\), so that \(k\)
    is the unique simple module in \(B_0(G)\) up to isomorphism. Since
    extensions between simple modules in distinct blocks vanish, any outgoing
    arrow at the vertex of \(k\) must be a loop. However, because \(G\) is
    \(p\)-perfect, Lemma~\ref{lem:no-loop} rules out a loop and hence yields
    \(p\nmid |G|\), a contradiction. Therefore \(u\ge2\).
    \end{proof}

    \begin{lemma}
    \label{lem:cycle-quiver}
    Let \(A\) be a basic algebra and let \(u\ge2\) be an integer.
    Assume that \(\st(A)\cong\Pc_u\). Then the non-loop quiver of \(A\)
    is \(Q_u\). Moreover, along the cycle there exist arrow
    representatives \(\alpha_i:i\to i+1\) satisfying
    \begin{equation}\label{eq:adjacent}
      (e_iAe_i)\alpha_i=e_iAe_{i+1}
      =\alpha_i(e_{i+1}Ae_{i+1}).
    \end{equation}
    \end{lemma}
    \begin{proof}
    Put \(\Gamma=kQ_u/J_u^u\) and take all vertex indices modulo \(u\).
    Let \(\bar e_i\) be the image of the trivial path at \(i\), and let
    \(\bar\alpha_i\) be the image of the arrow \(i\to i+1\).

    The images of paths of length less than \(u\) form a \(k\)-basis of
    \(\Gamma\). Among these paths, only the trivial path at \(i\) starts
    and ends at \(i\), and only the arrow \(i\to i+1\) goes from \(i\) to
    \(i+1\). Hence
    	\[
    		\bar e_i\Gamma\bar e_i=k\bar e_i,
    		\qquad
    		\bar e_i\Gamma\bar e_{i+1}=k\bar\alpha_i,
    	\]
    	which immediately implies
    	\[
    		(\bar e_i\Gamma\bar e_i)\bar\alpha_i
    		=\bar e_i\Gamma\bar e_{i+1}
    		=\bar\alpha_i(\bar e_{i+1}\Gamma\bar e_{i+1}).
    	\]
    The algebra \(\Gamma\) is a representation-finite Nakayama algebra, so
    \(\Pc_u\) is finite. Apply Lemma~\ref{lem:kase} to
    \(\st(A)\cong\st(\Gamma)\). It gives \(Q^\circ(A)\cong Q_u\) and
    arrow representatives \(\alpha_i\) satisfying \eqref{eq:adjacent}.
    \end{proof}

    \begin{proposition}
    \label{prop:cyclic}
    Let \(G\) be a finite \(p\)-perfect group, let \(P\in\Syl_p(G)\), and
    let \(A\) be a basic algebra of \(B_0(G)\). For every integer \(u\ge2\),
    the following conditions are equivalent.
    \begin{enumerate}[label=\textup{(\roman*)}]
      \item \(\st(B_0(G))\cong\Pc_u\).
      \item \(Q^\circ(A)\) is the oriented cycle \(Q_u\). With the vertices
            numbered along the cycle, one can choose representatives
            \(\alpha_i\in e_i(\rad A)e_{i+1}\) of its arrows such that
            \[
            (e_iAe_i)\alpha_i=e_iAe_{i+1}
            =\alpha_i(e_{i+1}Ae_{i+1})
            \qquad(i\in\Z/u\Z).
            \]
      \item \(P\) is nontrivial and cyclic, \(\ell(B_0(G))=u\), and the
            Brauer tree of \(B_0(G)\) is a star.
    \end{enumerate}
    \end{proposition}

    Lemma~\ref{lem:cycle-quiver} gives \textup{(i)}\(\Rightarrow\)\textup{(ii)}.
    We now prove that the quiver and the corner equalities in \textup{(ii)}
    force \(P\) to be cyclic. The argument uses the action of
    contragredient duality on the cycle.

    \begin{lemma}
    \label{lem:cycle-duality}
    Let \(B\) be a block invariant under contragredient duality.
    Assume that its non-loop quiver is \(Q_r\) for some \(r\ge2\), and
    number its simple modules in the direction of the cycle. Then
    duality acts on vertices by \(i\mapsto c-i\) for some \(c\in\Z/r\Z\).
    For the principal block with the trivial simple module labelled
    \(0\), one has \(c=0\).
    \end{lemma}
    \begin{proof}
    	Contragredient duality \(D\) permutes the simple \(B\)-modules, say
    	\(DS_i\cong S_{f(i)}\). The isomorphism
    	\[
    		\Ext^1_{kG}(S_i,S_{i+1})
    		\cong \Ext^1_{kG}(DS_{i+1},DS_i)
    	\]
    	gives a non-loop arrow \(f(i+1)\to f(i)\). In \(Q_r\) the unique
    	non-loop arrow from \(f(i+1)\) ends at \(f(i+1)+1\), so
    	\(f(i+1)=f(i)-1\) modulo \(r\). Thus \(f(i)=f(0)-i\). In the
    	principal block, \(S_0=k\) is self-dual, so \(f(0)=0\).
    \end{proof}

    Assume condition \textup{(ii)} of Proposition~\ref{prop:cyclic}.
    Choose the numbering so that the simple \(A\)-module \(S_0\) corresponds
    to the trivial \(kG\)-module under the Morita equivalence. Write
    \(J=\rad A\) and \(P_i=e_iA\) for the projective cover of \(S_i\).
    The algebra \(A\) is symmetric, and Lemma~\ref{lem:no-loop} excludes
    a loop at vertex \(0\).

    \begin{lemma}\label{lem:cartan-heart}
    If \(P\) is noncyclic and condition~\textup{(ii)} of
    Proposition~\ref{prop:cyclic} holds, then the following statements hold.
    \begin{enumerate}[label=\textup{(\roman*)}]
      \item The prime \(p\) is odd, \(u\) is even, and \(v=u/2\) is
            the only vertex of \(Q(A)\) that carries a loop.

      \item There exist integers \(a\ge2\) and \(b\ge1\) such that
            the Cartan matrix \(C=([P_j:S_i])_{i,j}\) has the form
            \[
              C=I_u+b\ones\ones^{\mathsf T}+(a-1)E_{vv},
            \]
            where \(\ones\) is the column vector of \(u\) ones and
            \(E_{vv}\) is the matrix unit at \((v,v)\).

      \item The heart \(\rad P_v/\soc P_v\) of \(P_v\) is decomposable.
    \end{enumerate}
    \end{lemma}
    \begin{proof}
    \textup{(i)} Put \(R_i=e_iAe_i\). For \(i\ne j\), let \(w_{ij}\) be the
    shortest path from \(i\) to \(j\) along the oriented cycle. Let \(\rho_i\)
    be the path from \(i\) to itself that traverses the cycle once. We use
    the same symbols for the images of these paths in \(A\).

    The corner equalities in Proposition~\ref{prop:cyclic}\textup{(ii)} give
    \(R_i\alpha_i=\alpha_iR_{i+1}\). Iteration gives \(R_iw=wR_j\) for each
    cycle path \(w\) from \(i\) to \(j\). In particular, \(R_i\rho_i=\rho_iR_i\).
    Every loop representative belongs to its vertex corner algebra. We can
    therefore move its contribution to the initial vertex. For \(i\ne j\), the
    remaining cycle path is \(\rho_i^n w_{ij}\) for some \(n\ge0\). Hence
    	\begin{equation}\label{eq:corners}
    		e_iAe_j=R_iw_{ij}=w_{ij}R_j
    		\qquad (i\ne j).
    	\end{equation}

    Let \(t\) be a symmetrizing linear form on \(A\). It pairs \(e_iAe_j\)
    with \(e_jAe_i\) by \((x,y)\mapsto t(xy)\). For each nonzero \(x\in e_iAe_j\),
    choose \(y\in A\) with \(t(xy)\ne0\). Replacing \(y\) by \(e_jye_i\)
    preserves this value. Symmetry gives nondegeneracy in the other variable.

    	For \(i\ne j\), right multiplication by \(w_{ji}\) maps \(e_iAe_j\) onto \(R_i\rho_i\), since \(w_{ij}w_{ji}=\rho_i\). If \(xw_{ji}=0\), then \(xy=0\) for every \(y\in e_jAe_i=w_{ji}R_i\), and nondegeneracy of the pairing forces \(x=0\). Therefore
    	\[
    		\dim_k e_iAe_j=\dim_k R_i\rho_i
    		\qquad (i\ne j).
    	\]
    The pairing gives \(\dim_k e_iAe_j=\dim_k e_jAe_i\). Hence all off-diagonal
    corner spaces have the same dimension \(b\). A cycle arrow has nonzero image,
    so \(b\ge1\). Since \(A\) is split basic, \(c_{ij}=[P_j:S_i]=\dim_k e_jAe_i\).
    Set \(a_i=\dim_k R_i-b\). Then
    	\[
    		C=b\ones\ones^{\mathsf T}
    		+\operatorname{diag}(a_0,\ldots,a_{u-1}).
    	\]

    	Because \(u\ge 2\), we have the chain of inclusions
    	\[
    		R_i\rho_i\subseteq e_iJ^2e_i
    		\subseteq e_iJe_i=\rad R_i.
    	\]
    Comparison of dimensions gives \(a_i\ge1\). If \(a_i=1\), the two
    outer spaces have the same dimension. Thus \(e_iJe_i=e_iJ^2e_i\),
    and vertex \(i\) carries no loop. Conversely, suppose \(i\) has no loop.
    Every positive-length path from \(i\) to itself traverses the cycle at
    least once. Moving the loop factors as above gives \(\rad R_i=R_i\rho_i\).
    Hence \(a_i=1\). Iterating \(R_i=ke_i+R_i\rho_i\) gives \(R_i=k[\rho_i]\)
    because \(\rho_i\) is nilpotent. In particular, \(a_0=1\) by
    Lemma~\ref{lem:no-loop}.

    Put \(D=|P|\). Let \(s_i\) be the dimension of the simple \(kG\)-module
    corresponding to \(S_i\). Its projective cover has dimension
    \(b\sum_j s_j+a_i s_i\). The restriction of this projective module to \(kP\)
    is free, so \(D\) divides its dimension. At \(i=0\), we have \(a_0=s_0=1\).
    Subtracting the dimension at \(i=0\) gives
    	\[
    		a_i s_i\equiv 1\pmod D.
    	\]
    In particular, \(p\nmid a_i\). Suppose \(a_i=a_j\) with \(i\ne j\).
    Subtract row \(j\) from row \(i\) in \(C\). Every entry of the resulting
    row is divisible by \(a_i\), so \(a_i\mid\det C\). By Brauer's theorem
    on Cartan elementary divisors, \(\det C\) is a power of \(p\)
    \cite{Linckelmann}. Thus \(a_i=1\).

    By Lemma~\ref{lem:cycle-duality}, contragredient duality sends \(S_i\)
    to \(S_{-i}\). Since \(A\) is symmetric, the injective envelope and the
    projective cover of each simple module are isomorphic. Thus duality sends
    \(P_i\) to \(P_{-i}\), and \(a_i=a_{-i}\). We have just shown that
    \(a_i=1\) whenever \(i\not\equiv-i\pmod u\). Also \(a_0=1\).
    A loop can therefore occur only if \(u\) is even, and then only at \(v=u/2\).

    If the quiver had no loops, \(A\) would be a Nakayama algebra of finite
    representation type. By Morita equivalence, \(B_0(G)\) would also have
    finite representation type. Theorem~\ref{thm:representation-type} would
    then force \(P\) to be cyclic. Thus \(u\) is even and \(v=u/2\) is
    the unique vertex with a loop. Suppose \(p=2\). The congruences
    \(a_i s_i\equiv1\pmod D\) imply that every \(s_i\) is odd. Since \(u\)
    is even, \(b\sum_j s_j+1\) is odd. This is the dimension of the projective
    cover of \(k\), so it is divisible by the even integer \(D\). This contradiction shows that \(p\ne2\). This proves \textup{(i)}.

    \textup{(ii)} Set \(a=a_v\). The loop at \(v\) gives \(a\ge2\), and
    \(a_i=1\) for all \(i\ne v\). Substitution in the expression for \(C\)
    gives \(C=I_u+b\ones\ones^{\mathsf T}+(a-1)E_{vv}\).
    This proves \textup{(ii)}.

    \textup{(iii)} Put \(\alpha=\alpha_{v-1}\) and \(\beta=\alpha_v\).
    Every positive-length path from \(v-1\) begins with \(\alpha\), since
    \(v-1\) has no loop. Left multiplication by \(\alpha\) therefore gives
    a surjection \(\pi_v\colon P_v\twoheadrightarrow\rad P_{v-1}\).
    It is a projective cover because \(\rad P_{v-1}\) has top \(S_v\).
    Put \(I=\ker(\pi_v)\). The columns of \(C\) give
    	\[
    		[I:S_j]=c_{jv}-c_{j,v-1}+\delta_{j,v-1}
    		=a\delta_{jv}.
    	\]
    	Thus \(I=Ie_v\) and \(\dim_k I=a\). Since \(\rho_v\) ends with \(\alpha\), we also have \(\rho_v I=0\).

    	For \(j\ne v\), the path \(w_{vj}\) starts with \(\beta\), so \eqref{eq:corners} gives \(\beta A e_j=e_vAe_j\). At \(v\), the same equality gives
    	\[
    		\beta A e_v=\beta w_{v+1,v}R_v
    		=\rho_v R_v=R_v\rho_v.
    	\]
    	Every component of \(\beta A\) therefore has dimension \(b\), whence \(\dim_k\beta A=ub\).

    	Since \(I=Ie_v\), the intersection \(\beta A\cap I\) lies in \(\rho_vR_v\). Using the same corner equalities and the absence of a loop at \(v-1\), we find
    	\[
    		\alpha R_v=R_{v-1}\alpha
    		=k[\rho_{v-1}]\alpha
    		=\alpha k[\rho_v],
    	\]
    	where the last equality uses \(\rho_{v-1}\alpha=\alpha\rho_v\). Multiplying on the left by \(w_{v,v-1}\) gives \(\rho_vR_v=\rho_vk[\rho_v]\). Hence \(\beta A\cap I\) is contained in \(k[\rho_v]\) and is annihilated by left multiplication by \(\rho_v\). Because \(k[\rho_v]\) is a truncated polynomial algebra generated by \(\rho_v\), the kernel of left multiplication by \(\rho_v\) is one-dimensional.

    Both \(\beta A\) and \(I\) are nonzero submodules of \(P_v\).
    Both contain its simple socle. The one-dimensional kernel computed above
    therefore gives
    	\[
    		\beta A\cap I=\soc P_v.
    	\]
    	Furthermore, both submodules lie in \(\rad P_v\), and their sum has dimension \(ub+a-1=\dim_k\rad P_v\). Therefore \(\rad P_v=\beta A+I\), yielding
    	\[
    		\frac{\rad P_v}{\soc P_v}
    		\cong
    		\frac{\beta A}{\soc P_v}\oplus\frac{I}{\soc P_v}.
    	\]
    The two summands are nonzero because \(ub\ge2\) and \(a\ge2\).
    Thus the heart of the projective module \(P_v\) is decomposable.
    This proves \textup{(iii)}.
    \end{proof}

    For any finite group \(X\), let \(\mu_p(X)\) denote the proportion of elements of \(X\) whose order is divisible by \(p\) (that is, the proportion of \(p\)-singular elements).

    \begin{lemma}\label{lem:density}
    If \(A\) satisfies condition~\textup{(ii)}
    of Proposition~\ref{prop:cyclic} and \(P\) is noncyclic, then the following statements hold.
    \begin{enumerate}[label=\textup{(\roman*)}]
      \item The parameter \(b\) in the Cartan matrix of
            Lemma~\ref{lem:cartan-heart} is equal to \(1\).

      \item With \(D=|P|\) and \(a\) as in
            Lemma~\ref{lem:cartan-heart}, the proportion of
            \(p\)-singular elements of \(G\) is
            \begin{equation}\label{eq:density}
              \mu_p(G)=\frac{a}{D}=\frac{D-1}{uD}.
            \end{equation}
    \end{enumerate}
    \end{lemma}
    \begin{proof}
    \textup{(i)} By Lemma~\ref{lem:cartan-heart}, \(p\) is odd and the
    projective module \(P_v\) has a decomposable heart. The principal block
    \(B_0(G)\) has noncyclic defect group \(P\), so it is wild by
    Theorem~\ref{thm:representation-type}. The Morita equivalence between
    \(A\) and \(B_0(G)\) preserves projective covers and their hearts.
    Thus the projective cover corresponding to \(P_v\) in \(B_0(G)\) has
    a decomposable heart. By Lemma~\ref{lem:kawata}, the Cartan matrix of
    \(B_0(G)\) has an off-diagonal entry equal to \(1\). The Morita
    equivalence preserves composition multiplicities, so \(C\) also
    has such an entry. All off-diagonal entries of \(C\) equal \(b\),
    so \(b=1\).
    This proves \textup{(i)}.

    \textup{(ii)} Write \(C=T+\ones\ones^{\mathsf T}\) with
    \(T=I_u+(a-1)E_{vv}\). The congruence \(as_v\equiv1\pmod D\)
    from the proof of Lemma~\ref{lem:cartan-heart} gives \(p\nmid a\).
    Thus \(T\) has rank \(u\) modulo \(p\). The matrix
    \(\ones\ones^{\mathsf T}\) has rank one, so \(C\) has rank at least
    \(u-1\) modulo \(p\).

    	By Brauer's theorem on Cartan elementary divisors \cite{Linckelmann}, the invariant factors of \(C\) are powers of \(p\) with largest invariant factor \(D\). The modulo-\(p\) rank bound implies that at most one invariant factor is divisible by \(p\), so all remaining invariant factors equal \(1\) and \(|\det C|=D\). Over \(\mathbb Q\), the matrix determinant lemma gives
    	\[
    		\det C
    		=\det T\bigl(1+\ones^{\mathsf T}T^{-1}\ones\bigr)
    		=a\left(1+(u-1)+\frac1a\right)
    		=ua+1,
    	\]
    	whence \(D=ua+1\).

    	Let \(\varphi_0\) be the Brauer character of the trivial \(kG\)-module, corresponding to \(S_0\). Since \(\varphi_0\) takes the constant value \(1\) on every \(p\)-regular element, Lemma~\ref{lem:brauer-orthogonality} gives
    	\[
    		(C^{-1})_{00}
    		=\langle\varphi_0,\varphi_0\rangle_{p\text{-reg}}
    		=\frac{|G_{p\text{-reg}}|}{|G|}
    		=1-\mu_p(G).
    	\]
    	Let \(C_{\widehat{0}}\) be the principal submatrix obtained by deleting
    	row and column \(0\). Since \(v\ne0\), the corresponding submatrix of
    	\(T\) has one diagonal entry \(a\) and \(u-2\) diagonal entries equal
    	to \(1\). The same determinant formula gives
    	\(\det C_{\widehat{0}}=(u-1)a+1\). By Cramer's rule,
    	\[
    		\mu_p(G)=1-(C^{-1})_{00}
    		=1-\frac{\det C_{\widehat{0}}}{\det C}
            =\frac{a}{D}=\frac{D-1}{uD}.
        \]
    This proves \textup{(ii)}.
    \end{proof}

    The local reduction in Lemma~\ref{lem:local-quotient} uses the density
    formula \eqref{eq:density} and the centralizer condition in
    Theorem~\ref{thm:triangulated-generation}. Lemma~\ref{lem:cohomology}
    gives the required triangulated generation by \(k\) and the vanishing
    \(H^{2j}(G,k)=0\) for \(1\le j<u\) used to prove cyclicity.

    \begin{lemma}\label{lem:cohomology}
    If \(A\) satisfies condition~\textup{(ii)}
    of Proposition~\ref{prop:cyclic} and \(P\) is noncyclic, then the following statements hold.
    \begin{enumerate}[label=\textup{(\roman*)}]
      \item The trivial module \(k\) generates
            \(\underline{\operatorname{mod}} B_0(G)\) as a
            triangulated category.

      \item For every integer \(j\) with \(1\le j<u\), we have
            \begin{equation}\label{eq:vanishing}
              \underline{\Hom}_{kG}(\Omega^{2j}k,k)=0.
            \end{equation}
    \end{enumerate}
    \end{lemma}
    \begin{proof}
    We work over the basic algebra \(A\) and write \(k=S_0\). The Morita
    equivalence with \(B_0(G)\) induces a triangulated equivalence of stable
    module categories. It commutes with \(\Omega\) up to isomorphism.
    Since \(B_0(G)\) is a direct factor of \(kG\), stable morphisms between
    modules in \(B_0(G)\) agree with those computed over \(kG\).
    Let \(\mathcal T\) be the triangulated subcategory of
    \(\underline{\operatorname{mod}} A\) generated by \(k\).

    \emph{Case \(u=2\).} Here \(v=1\).

    \textup{(i)} By Lemmas~\ref{lem:cartan-heart} and~\ref{lem:density},
    \(\Omega k=\rad P_0\) has composition factors \(k\) and \(S_1\), each
    with multiplicity one. Since \(A\) is symmetric, \(\soc P_0\cong k\).
    This socle lies in \(\rad P_0\), so we have a short exact sequence
    \[
      0\longrightarrow k\longrightarrow\Omega k
        \longrightarrow S_1\longrightarrow0.
    \]
    Both \(k\) and \(\Omega k\) lie in \(\mathcal T\). The associated
    triangle gives \(S_1\in\mathcal T\). Thus \(\mathcal T\) contains both
    simple \(A\)-modules. Induction on composition length proves \textup{(i)}.

    \textup{(ii)} The only arrow leaving \(0\) is \(0\to1\). Hence
    \(\rad P_0\) has projective cover \(\pi_1\colon P_1\twoheadrightarrow\rad P_0\).
    The trivial module \(k\) occurs once in \(P_1\) and once in \(\rad P_0\).
    Thus every composition factor of \(\Omega^2 k=\ker(\pi_1)\) is isomorphic to
    \(S_1\). It follows that \(\Hom_A(\Omega^2 k,k)=0\), and hence
    \(\underline{\Hom}_{kG}(\Omega^2 k,k)=0\). This proves \textup{(ii)}
    for the only required index \(j=1\).

    \emph{Case \(u>2\).} By Lemma~\ref{lem:cartan-heart}, \(u=2v\).

    \textup{(i)} Fix \(i\ne v\). By Lemmas~\ref{lem:cartan-heart}
    and~\ref{lem:density}, the projective module \(P_i\) has composition
    length \(u+1\). Its top \(S_i\) occurs twice as a composition factor and every other simple
    module occurs once. Hence each simple module occurs once in \(\rad P_i\).
    The only arrow leaving \(i\) is \(i\to i+1\). Thus \(\rad P_i\) has
    top \(S_{i+1}\). Write \(\pi_{i+1}\colon P_{i+1}\twoheadrightarrow\rad P_i\)
    for its projective cover. If \(i+1\ne v\), the module \(P_{i+1}\) also
    has length \(u+1\). The kernel of \(\pi_{i+1}\) then has length one.
    It equals the simple socle of \(P_{i+1}\). By symmetry of \(A\), we get
    \[
      \Omega^2S_i\cong S_{i+1}\qquad(i,i+1\ne v).
    \]
    The indices \(1-v,\ldots,v-1\) represent all vertices except \(v\)
    modulo \(u\). Since \(\Omega\) is an autoequivalence of the stable
    module category, we can iterate this isomorphism in both directions
    from \(S_0=k\). This gives
    \begin{equation}\label{eq:shifts}
      S_i\simeq\Omega^{2i}k\qquad(1-v\le i\le v-1).
    \end{equation}

    Thus \(\mathcal T\) contains \(S_i\) for every \(i\ne v\). It also contains
    \(R=\rad P_0=\Omega k\). The simple module \(S_v\) occurs exactly once in
    a composition series of \(R\). Choose consecutive terms \(N'\subset N\)
    with \(N/N'\cong S_v\). Every composition factor of \(N'\) and of \(R/N\)
    lies in \(\mathcal T\). By induction on composition length, both modules
    belong to \(\mathcal T\). The short exact sequences
    \[
      0\longrightarrow N\longrightarrow R\longrightarrow R/N\longrightarrow0,
      \qquad
      0\longrightarrow N'\longrightarrow N\longrightarrow S_v\longrightarrow0
    \]
    give distinguished triangles. The first gives \(N\in\mathcal T\).
    The second gives \(S_v\in\mathcal T\). Thus \(\mathcal T\) contains every
    simple \(A\)-module. Induction on composition length gives
    \(\mathcal T=\underline{\operatorname{mod}} A\). This proves \textup{(i)}.

    \textup{(ii)} For \(1\le t\le u-2\), put \(j=1-v\) and \(i=j+t\).
    These indices lie in the range of \eqref{eq:shifts} and represent distinct
    vertices. Applying the autoequivalence \(\Omega^{2j}\) to morphisms in
    \(\underline{\Hom}_A(\Omega^{2t}k,k)\) gives
    \[
      \underline{\Hom}_A(\Omega^{2t}k,k)
      \cong\underline{\Hom}_A(\Omega^{2i}k,\Omega^{2j}k)
      \cong\underline{\Hom}_A(S_i,S_j)=0.
    \]

    It remains to consider \(t=u-1\). By \eqref{eq:shifts},
    \(\Omega^{u-2}k\simeq S_{v-1}\). The projective cover
    \(\pi_v\colon P_v\twoheadrightarrow\rad P_{v-1}\) from the proof of
    Lemma~\ref{lem:cartan-heart} has kernel \(I\). Thus \(I\) represents
    \(\Omega^2 S_{v-1}\simeq\Omega^u k\) in the stable module category.
    Equation~\eqref{eq:shifts} also gives \(\Omega^{-(u-2)}k\simeq S_{1-v}=S_{v+1}\),
    where the vertex indices are taken modulo \(u\).
    Applying \(\Omega^{-(u-2)}\) to morphisms in
    \(\underline{\Hom}_A(\Omega^{2u-2}k,k)\) gives
    \[
      \underline{\Hom}_A(\Omega^{2u-2}k,k)
      \cong\underline{\Hom}_A(I,S_{v+1}).
    \]
    Every composition factor of \(I\) is isomorphic to \(S_v\) by the proof
    of Lemma~\ref{lem:cartan-heart}. Hence \(\Hom_A(I,S_{v+1})=0\), and
    the stable morphism space also vanishes. This proves \textup{(ii)}.
    \end{proof}

    \begin{lemma}
    \label{lem:local-quotient}
    Let \(p\) be odd and let \(P\in\Syl_p(G)\) be nontrivial. Put
    \(D=|P|\). Assume that \(C_G(x)\) is \(p\)-nilpotent for every
    element \(x\in G\) of order \(p\). Suppose also that
    \[
      \mu_p(G)=\frac{D-1}{uD}
    \]
    for some positive integer \(u\). Set
    \[
      L=N_G(Z(J(P))),\qquad K=O_{p'}(L),\qquad
      H=L/K,\qquad \bar P=PK/K.
    \]
    Then \(H=\bar P\rtimes E\) for a \(p'\)-group \(E\) of order \(u\)
    acting freely on \(\bar P\setminus\{1\}\). Identifying \(P\) with
    \(\bar P\), we obtain an isomorphism of graded algebras
    \begin{equation}\label{eq:local-density}
      \Ext_{kG}^*(k,k)\cong\bigl(\Ext_{kP}^*(k,k)\bigr)^E.
    \end{equation}
    \end{lemma}
    \begin{proof}
    Write \(Z=Z(J(P))\). Since \(Z\) is characteristic in \(P\), we have \(P\le L\).
    Every nonidentity \(p\)-element \(x\) has a power \(y\) of order \(p\).
    Then \(C_G(x)\le C_G(y)\). Subgroups of \(p\)-nilpotent groups are
    \(p\)-nilpotent, so Lemma~\ref{lem:zj-fusion} gives control of strong
    \(p\)-fusion by \(L\).

    Fix \(Y\in\{G,L\}\) and \(x\in P\setminus\{1\}\). The elements of \(Y\)
    with \(p\)-part equal to \(x\) form the set \(xO_{p'}(C_Y(x))\).
    Thus the elements whose \(p\)-part belongs to the conjugacy class \(x^Y\)
    contribute the following proportion to \(\mu_p(Y)\):
    	\[
    		\frac{|x^Y|\,|O_{p'}(C_Y(x))|}{|Y|}
    		=\frac{1}{|C_Y(x)|_p}.
    	\]
    Conjugating a Sylow \(p\)-subgroup of \(C_Y(x)\) containing \(x\)
    into \(P\) yields
    	\[
    		|C_Y(x)|_p=\max_{y\in x^Y\cap P}|C_P(y)|.
    	\]
    	Because \(G\) and \(L\) induce the same conjugacy classes on \(P\),
    	their contributions agree class by class, giving \(\mu_p(G)=\mu_p(L)\).
    	Since \(K\) is a \(p'\)-group, the \(p\)-regular elements of \(L\)
    	are precisely the inverse image of the \(p\)-regular elements of
    	\(H=L/K\). Hence \(|L_{p\text{-reg}}|=|K|\,|H_{p\text{-reg}}|\), and
    	\(\mu_p(H)=\mu_p(L)=\mu_p(G)\).

    Set \(A=ZK/K\). Fix \(1\ne z\in Z\) and put \(T=O_{p'}(C_L(z))\).
    The subgroups \(T\) and \(Z\) are normal in \(C_L(z)\) and have coprime
    orders. Hence \(T\) centralizes \(Z\). Since \(C_L(Z)\le C_L(z)\), we
    have \(T\unlhd C_L(Z)\). Also \(C_L(Z)\unlhd L\), so
    \(T\le O_{p'}(C_L(Z))\le K\). Conversely, the normal subgroups \(K\)
    and \(Z\) of \(L\) have coprime orders and centralize each other.
    Thus \(K\le T\) and \(T=K\). If \(gK\) centralizes \(zK\), then
    \(gzg^{-1}z^{-1}\in Z\cap K=1\). Hence
    	\[
    		C_H(zK)=C_L(z)/K,
    	\]
    	which is a \(p\)-group by the \(p\)-nilpotence of \(C_L(z)\).

    Put \(s=|A|>1\) and \(c=|H|_{p'}\). Let \(S\) consist of the identity
    and all \(p\)-singular elements of \(H\). Each \(H\)-orbit on
    \(A\setminus\{1\}\) has size divisible by \(c\), so \(c\mid s-1\).
    For \(1\ne a\in A\), the centralizer \(C_H(a)\) is a \(p\)-group.
    Thus \(a\) fixes no element of \(H\setminus S\) under conjugation.
    The action of \(A\) on \(H\setminus S\) is free, so \(s\mid|H\setminus S|\).
    Since \(s\mid |H|\), we obtain \(s\mid |S|\).

    	Since \(K\) is a \(p'\)-group, \(\bar P\) is a Sylow \(p\)-subgroup of \(H\) of order \(D\). The density formula together with the inclusion \(\bar P\subseteq S\) gives
    	\[
    		|S|=1+\frac{c(D-1)}{u}\ge D,
    	\]
    	whence \(u\le c\). Because \(s\mid |S|\) and \(s\mid D\), we also obtain
    	\[
    		0\equiv u|S|=u+c(D-1)\equiv u-c\pmod{s}.
    	\]
    Since \(u\le c\le s-1\), the congruence forces \(c=u\). Hence
    \(|S|=D=|\bar P|\). As \(\bar P\subseteq S\), we get \(S=\bar P\).
    The set \(S\) is invariant under conjugation, so \(\bar P\unlhd H\).

    By the Schur--Zassenhaus theorem, \(H=\bar P\rtimes E\) for a complement
    \(E\) of order \(c=u\). Suppose \(1\ne e\in E\) centralizes
    \(1\ne x\in\bar P\). Then \(xe\) is a \(p\)-singular element outside
    \(\bar P\). This contradicts \(S=\bar P\). Thus \(E\) acts freely
    on \(\bar P\setminus\{1\}\).

    Theorem~\ref{thm:stable-elements} identifies \(H^*(G,k)\) with
    \(H^*(L,k)\) by restriction. Inflation gives the second isomorphism
    below by Lemma~\ref{lem:averaging}. The final isomorphism comes from
    restriction to the normal Sylow \(p\)-subgroup \(\bar P\). Inner
    automorphisms of \(\bar P\) act trivially on its cohomology. These
    isomorphisms give
    	\[
    		H^*(G,k)\cong H^*(L,k)\cong H^*(H,k)
    		\cong H^*(\bar P,k)^E.
    	\]
    Identifying \(P\) with \(\bar P\) gives \eqref{eq:local-density}.
    \end{proof}

    \begin{lemma}
    \label{lem:cyclicity-from-cohomology}
    Let \(p\) be odd, let \(P\) be a finite abelian \(p\)-group, and
    let \(E\) be a finite \(p'\)-group acting on \(P\) by automorphisms.
    Put \(u=|E|\). Assume that \(E\) contains an involution \(t\) acting
    by inversion on \(P\) and that \(H^{2j}(P,k)^E=0\) for every
    \(1\le j<u\). Then \(P\) is cyclic.
    \end{lemma}
    \begin{proof}
    The involution in \(E\) makes \(u\) even, so \(u\ge2\). For
    \(\xi\in H^2(P,k)\), consider the polynomial
    	\[
    	F_\xi(T)=\prod_{g\in E}(T-g\xi)
    	\]
    in the commutative even-degree subring of \(H^*(P,k)\).
    The group \(E\) permutes the linear factors, so the coefficient of \(T^{u-j}\) belongs to \(H^{2j}(P,k)^E\). By hypothesis,
    all coefficients except the leading and constant coefficients vanish.
    Thus \(F_\xi(T)=T^u+c_\xi\). Both \(\xi\) and \(t\xi\) are roots, so
    \(\xi^u=(t\xi)^u\).

    Suppose \(P\) is noncyclic. Write \(P=C\times C'\times P_0\), where
    \(C\) and \(C'\) are nontrivial cyclic \(p\)-groups. Choose nonzero classes
    \(\alpha\in H^1(C,k)\) and \(\beta\in H^1(C',k)\). Let \(w_C\in H^2(C,k)\)
    be the reduction of a generator of \(H^2(C,\Z)\). For a generator \(c\) of
    \(C\), the standard periodic resolution alternates multiplication by \(c-1\)
    and by \(\sum_{g\in C}g\) \cite{Brown}. On trivial coefficients, these maps
    induce zero and multiplication by \(|C|\), respectively. Thus the integral
    degree-two generator has nonzero image \(w_C\). Over \(k\), the identity
    maps between free modules two degrees apart lift the augmentation cochain
    in degree two. This cochain generates \(H^2(C,k)\), so multiplication by
    \(w_C\) gives the periodicity isomorphisms. Each cohomology group has
    dimension one, and graded commutativity gives \(\alpha^2=0\). Hence
    \(H^*(C,k)=\Lambda_k(\alpha)\otimes_k k[w_C]\).

    Let \(x_1,x_2,w\) be the pullbacks of \(\alpha,\beta,w_C\) along the
    corresponding projections. Put \(\eta=x_1x_2\). The degree-one classes
    square to zero, so \(\eta^2=0\). By the K\"unneth formula,
    \(w^{u-1}\eta\) corresponds to the nonzero tensor
    \((w_C^{u-1}\alpha)\otimes\beta\otimes1\).

    Inversion commutes with the factor projections. It acts by \(-1\)
    on degree-one classes and on \(H^2(C,\Z)\cong\Hom(C,\mathbb Q/\Z)\).
    Coefficient reduction and pullback therefore give \(tw=-w\) and
    \(t\eta=\eta\). Apply \(\xi^u=(t\xi)^u\) to \(\xi=w+\eta\). Since
    \(\eta^2=0\) and \(u\) is even, the binomial expansion gives
    	\[
    	0=(w+\eta)^u-(-w+\eta)^u
    	=2u\,w^{u-1}\eta.
    	\]
    Indeed, \((w+\eta)^u=w^u+u w^{u-1}\eta\) and
    \((-w+\eta)^u=w^u-u w^{u-1}\eta\). This is impossible because
    \(p\nmid 2u\) and \(w^{u-1}\eta\ne0\). Hence \(P\) is cyclic.
    \end{proof}

    \begin{lemma}
    \label{lem:cyclic-from-quiver}
    Under condition \textup{(ii)} of Proposition~\ref{prop:cyclic}, the
    Sylow \(p\)-subgroup \(P\) is nontrivial and cyclic.
    \end{lemma}
    \begin{proof}
    The principal block has non-loop quiver \(Q_u\) with \(u\ge2\).
    Thus \(P\ne1\) by Maschke's theorem. Suppose \(P\) is noncyclic.
    Lemma~\ref{lem:cartan-heart} shows that \(p\) is odd and \(u\) is even.

    By Lemma~\ref{lem:cohomology}, \(k\) generates
    \(\underline{\operatorname{mod}} B_0(G)\) as a triangulated category.
    Theorem~\ref{thm:triangulated-generation} therefore shows that
    \(C_G(x)\) is \(p\)-nilpotent for each element \(x\) of order \(p\).
    Apply Lemma~\ref{lem:local-quotient} with the density formula
    \eqref{eq:density}. It gives a \(p'\)-group \(E\) of order \(u\)
    acting freely on \(P\setminus\{1\}\), together with the graded algebra
    isomorphism \eqref{eq:local-density}.

    Choose an involution \(t\in E\), which exists since \(u\) is even.
    Set \(f(x)=x^{-1}t(x)\) for \(x\in P\). If \(f(x)=f(y)\), then
    \(yx^{-1}=t(yx^{-1})\). The fixed-point-free action of \(t\) on
    \(P\setminus\{1\}\) gives \(y=x\). Thus \(f\) is injective and hence
    surjective. Since \(t(f(x))=f(x)^{-1}\), the automorphism \(t\) acts by
    inversion on all of \(P\). It follows that \(P\) is abelian.

    By dimension shifting, \eqref{eq:vanishing} gives \(H^{2j}(G,k)=0\)
    for \(1\le j<u\). Equation~\eqref{eq:local-density} then gives
    \(H^{2j}(P,k)^E=0\) in the same range. Lemma~\ref{lem:cyclicity-from-cohomology}
    forces \(P\) to be cyclic, a contradiction.
    \end{proof}

    Let \(d\ge2\) and \(L\ge d\). In \(kQ_d/J_d^L\), let \(z\) be the sum
    of all length-\(d\) circuits. This element belongs to the radical and
    commutes with every vertex idempotent. It also commutes with every arrow,
    since moving a circuit past the arrow gives the circuit at the next vertex.
    Thus \(z\) is central. Its products with the vertex idempotents give the
    individual circuits, which generate \(J_d^d/J_d^L\).
    Theorem~\ref{thm:central-reduction} gives
    \begin{equation}\label{eq:cycle-truncation}
    	\st(kQ_d/J_d^L)\cong\Pc_d.
    \end{equation}

    \begin{lemma}
    \label{lem:star}
    Let \(B\) be a block and put \(e=\ell(B)\). If \(e=1\), then
    \(\st(B)\cong\Pc_1\). If \(B\) has nontrivial cyclic defect and
    \(e\ge2\), the following conditions are equivalent.
    \begin{enumerate}[label=\textup{(\roman*)}]
      \item \(\st(B)\cong\Pc_e\).
      \item The non-loop Gabriel quiver of \(B\) is \(Q_e\).
      \item The Brauer tree of \(B\) is a star.
    \end{enumerate}
    \end{lemma}
    \begin{proof}
    If \(B\) has a unique simple module \(S\), every nonzero torsion class
    contains \(S\) as a quotient of one of its objects. Closure under
    extensions then gives every \(B\)-module. The zero class and the whole
    module category are functorially finite. Thus Theorem~\ref{thm:air}
    gives \(\st(B)\cong\two=\Pc_1\).

    Now suppose \(e\ge2\). By Theorem~\ref{thm:cyclic-defect}, we may work
    with the basic Brauer tree algebra of \(B\).

    \(\textup{(i)}\Rightarrow\textup{(ii)}\). Lemma~\ref{lem:cycle-quiver} gives \(Q^\circ(B)\cong Q_e\).

    \(\textup{(ii)}\Rightarrow\textup{(iii)}\). If the tree were not a star, it would contain
    a path of at least three edges. An internal edge of this path has two
    endpoints of valency at least two. By Lemma~\ref{lem:brauer-quiver},
    each endpoint contributes a non-loop arrow from this edge to its successor
    in the cyclic ordering. The successors are distinct because two edges of a
    tree cannot share both endpoints. The corresponding quiver vertex would
    therefore have two distinct non-loop out-neighbors. This contradicts
    \(Q^\circ(B)\cong Q_e\).

    \(\textup{(iii)}\Rightarrow\textup{(i)}\). The center of the star gives the oriented cycle
    \(Q_e\). Each leaf contributes at most a loop. By Lemma~\ref{lem:multiplicities},
    we may set all vertex multiplicities equal to one without changing \(\st(B)\).
    The resulting basic Brauer tree algebra is \(kQ_e/J_e^{e+1}\).
    Equation~\eqref{eq:cycle-truncation} gives \(\st(B)\cong\Pc_e\).
    \end{proof}

    \begin{proof}[Proof of Proposition~\ref{prop:cyclic}]
    \(\textup{(i)}\Rightarrow\textup{(ii)}\). Morita invariance gives \(\st(A)\cong\Pc_u\).
    Lemma~\ref{lem:cycle-quiver} gives \(Q^\circ(A)\cong Q_u\) and the
    required corner equalities.

    \(\textup{(ii)}\Rightarrow\textup{(iii)}\). By Lemma~\ref{lem:cyclic-from-quiver}, \(P\) is
    nontrivial and cyclic. The quiver \(Q^\circ(A)\) has \(u\) vertices,
    so \(\ell(B_0(G))=u\). The quiver criterion in Lemma~\ref{lem:star}
    shows that the principal Brauer tree is a star.

    \(\textup{(iii)}\Rightarrow\textup{(i)}\). Apply Lemma~\ref{lem:star} to the
    principal block with its \(u\)-edge Brauer star. It gives
    \(\st(B_0(G))\cong\Pc_u\).
    \end{proof}

    \begin{lemma}
    \label{lem:inertial}
    Let \(P\) be a nontrivial cyclic Sylow \(p\)-subgroup of \(G\), and
    put \(h=[N_G(P):C_G(P)]\). Then \(\ell(B)\mid h\) for every
    \(B\in\Bl_p(G)\), and \(\ell(B_0(G))=h\mid p-1\).
    \end{lemma}

    \begin{proof}
    The subgroup \(P\) lies in \(C_G(P)\) and is a Sylow \(p\)-subgroup
    of \(N_G(P)\). Thus \(h\) is coprime to \(p\). The quotient
    \(N_G(P)/C_G(P)\) acts faithfully on \(P\). Let \(P_1\) be the unique
    subgroup of \(P\) of order \(p\). The kernel of
    \(\Aut(P)\to\Aut(P_1)\) is a \(p\)-group. Thus the quotient also acts
    faithfully on \(P_1\), which gives \(h\mid p-1\). Every nontrivial
    subgroup \(D\le P\) contains \(P_1\), so the action on \(D\) is faithful.

    Fix \(1\ne D\le P\). Since \(D\) is characteristic in \(P\), we
    have \(N_G(P)\le N_G(D)\). For \(g\in N_G(D)\), both \(P\) and
    \(gPg^{-1}\) are Sylow \(p\)-subgroups of \(C_G(D)\). Thus
    \(cg\in N_G(P)\) for some \(c\in C_G(D)\). The elements \(g\) and \(cg\)
    induce the same automorphism of \(D\). Hence \(N_G(D)\) and \(N_G(P)\)
    have the same image in \(\Aut(D)\), of order \(h\). For a maximal
    \(B\)-Brauer pair \((D,b_D)\) with \(D\ne1\), Theorem~\ref{thm:cyclic-defect}
    now gives
    	\[
    	\ell(B)=[N_G(D,b_D):C_G(D)]
    	\ \mid\ [N_G(D):C_G(D)]=h.
    	\]
    For a defect-zero block, \(\ell(B)=1\) divides \(h\). The normalizer
    \(N_G(P)\) stabilizes the principal block of \(kC_G(P)\).
    Theorem~\ref{thm:cyclic-defect} therefore gives
    \(\ell(B_0(G))=[N_G(P):C_G(P)]=h\).
    \end{proof}

    The Brauer trees thus determine the block posets, while the inertial indices show that the principal factor has the largest parameter. Combining these ingredients completes the proof of Theorem~\ref{thm:product-body}.

    \begin{proof}[Proof of Theorem~\ref{thm:product-body}]
    \(\textup{(i)}\Rightarrow\textup{(ii)}\). Lemma~\ref{lem:factors} gives the required multiset
    of numbers of simple modules. By Lemma~\ref{lem:principal},
    \(\st(B_0(G))\cong\Pc_u\) for some \(u\ge2\).
    Proposition~\ref{prop:cyclic} shows that \(P\) is nontrivial and cyclic.
    Each block has a defect group contained in a conjugate of \(P\). Thus
    each block with at least two simple modules has nontrivial cyclic defect.
    By Lemma~\ref{lem:factors}, its poset is \(\Pc_{\ell(B)}\).
    Lemma~\ref{lem:star} now gives the star condition for each of these blocks.

    \(\textup{(ii)}\Rightarrow\textup{(i)}\). Lemma~\ref{lem:star} gives
    \(\st(B)\cong\Pc_{\ell(B)}\) for every block \(B\). Taking the product
    over the blocks in \eqref{eq:product} gives \(\st(kG)\cong\prod_{i=1}^s\Pc_{d_i}\).

    Set \(h=\ell(B_0(G))=[N_G(P):C_G(P)]\). By Lemma~\ref{lem:inertial},
    each \(\ell(B)\) divides \(h\), and \(h\mid p-1\). Since \(h\) itself
    occurs among the \(d_i\), we have \(h=m\). Thus the principal factor is
    \(\Pc_m\), and \(d_i\mid m\mid p-1\) for every \(i\).
    Since \(m\ge2\), the prime \(p\) is odd.
    \end{proof}

    \section{The poset product criterion for
      \texorpdfstring{\(p\)}{p}-solvable groups}
    \label{sec:orbit}

    Suppose \(G\) is \(p\)-solvable with a nontrivial cyclic Sylow
    \(p\)-subgroup. Put \(N=O_{p'}(G)\). We first determine the structure
    of \(G/N\). We then compute the block factors of \(\st(kG)\) from the
    stabilizers for the action of \(G/N\) on \(\Irr(N)\).

    \begin{lemma}\label{lem:cyclic-centralizer}
    	Let \(P\) be a cyclic Sylow \(p\)-subgroup of \(G\), and let
    	\(1\ne D\le P\). Setting \(C=C_G(D)\), we have
    	\[
    	N_C(P)=C_G(P), \qquad C=O_{p'}(C)P.
    	\]
    	In particular, if \(D\unlhd G\) and \(O_{p'}(G)=1\), then \(C=P\unlhd G\).
    \end{lemma}
    \begin{proof}
    The cyclic group \(P\) centralizes \(D\), so \(P\) is a Sylow
    \(p\)-subgroup of \(C\). The proof of Lemma~\ref{lem:inertial} shows
    that the image of \(N_G(P)\) in \(\Aut(P)\) acts faithfully on \(D\).
    Each element of \(N_C(P)\) centralizes \(D\), so it acts trivially
    on \(P\). Conversely, \(C_G(P)\) centralizes \(D\) and normalizes \(P\).
    Thus \(N_C(P)=C_G(P)=C_C(P)\). Burnside's normal \(p\)-complement
    theorem gives \(C=O_{p'}(C)P\).

    If \(D\unlhd G\), then \(C\unlhd G\), and since \(O_{p'}(C)\) is
    characteristic in \(C\), we obtain \(O_{p'}(C)\unlhd G\). Under the
    assumption \(O_{p'}(G)=1\), this forces \(O_{p'}(C)=1\) and therefore
    \(C=P\unlhd G\).
    \end{proof}

    \begin{lemma}\label{lem:reduced-quotient}
    	Let \(G\) be a \(p\)-solvable group with a nontrivial cyclic Sylow
    	\(p\)-subgroup \(P\). Put \(H=G/O_{p'}(G)\), let
    	\(\bar P\) be the image of \(P\) in \(H\), and set \(h=\ell(B_0(G))\).
    	Then \(H=\bar P\rtimes C_h\) with faithful action of \(C_h\) on \(\bar P\).
    \end{lemma}
    \begin{proof}
    Every normal \(p'\)-subgroup of \(H\) lifts to a normal \(p'\)-subgroup
    of \(G\). Thus \(O_{p'}(H)=1\). The group \(H\) is \(p\)-solvable and
    has Sylow \(p\)-subgroup \(\bar P\cong P\). A minimal nontrivial normal
    subgroup of \(H\) is a direct power of a simple group. By \(p\)-solvability
    it is either a \(p\)-group or a \(p'\)-group. The latter possibility is
    excluded by \(O_{p'}(H)=1\). Hence \(D=O_p(H)\ne1\).
    Lemma~\ref{lem:cyclic-centralizer} gives \(C_H(D)=\bar P\unlhd H\).
    Since \(D\le\bar P\) and \(\bar P\) is abelian, \(C_H(\bar P)=\bar P\).
    The Schur--Zassenhaus theorem gives a complement to \(\bar P\) in \(H\).
    It acts faithfully on \(\bar P\). Restriction to the subgroup of order
    \(p\) embeds this complement into \(\Aut(C_p)\), so it is cyclic.
    By Lemmas~\ref{lem:inertial} and~\ref{lem:averaging}, its order is
    	\[
    	[N_H(\bar P):C_H(\bar P)]=\ell(B_0(H))=\ell(B_0(G))=h. \qedhere
    	\]
    \end{proof}

    \begin{lemma}\label{lem:semidirect-algebra}
    	Let \(P=C_{p^n}\) with \(n\ge 1\), and let \(C_e\) act faithfully
    	on \(P\), where \(p\nmid e\). If \(e\ge 2\), then
    	\[
    	k[P\rtimes C_e]\cong kQ_e/J_e^{p^n},
    	\qquad \st(k[P\rtimes C_e])\cong\Pc_e,
    	\]
    	and the group \(P\rtimes C_e\) is \(p\)-perfect. For \(e=1\), the support \(\tau\)-tilting poset is \(\Pc_1\).
    \end{lemma}
    \begin{proof}
    Put \(q=p^n\). Choose generators \(x\) of \(P\) and \(c\) of \(C_e\).
    Write \(cxc^{-1}=x^r\) and let \(\zeta\) be the image of \(r\) in
    \(k^\times\). The kernel of \(\Aut(P)\to\Aut(P/\Phi(P))\) is a \(p\)-group,
    so \(\zeta\) has order \(e\). Put \(z=x-1\). Then \(kP=k[z]/(z^q)\) and
    \(czc^{-1}\equiv\zeta z\pmod{z^2}\). The element
    	\[
    	y=\frac1e\sum_{h=0}^{e-1}
    	\zeta^{-h} c^h zc^{-h}
    	\]
    satisfies \(cyc^{-1}=\zeta y\) and \(y\equiv z\pmod{z^2}\).
    The change of basis from \(1,z,\ldots,z^{q-1}\) to
    \(1,y,\ldots,y^{q-1}\) is triangular with diagonal entries one.
    Thus the powers of \(y\) form a basis of \(kP\), and \(y^q=0\).

    Assume \(e\ge2\). For \(i\in\Z/e\Z\), set
    \(\varepsilon_i=e^{-1}\sum_{h=0}^{e-1}\zeta^{ih}c^h\).
    These primitive idempotents of \(kC_e\) satisfy
    \(c\varepsilon_i=\zeta^{-i}\varepsilon_i\). Since \(cy=\zeta yc\),
    we have \(\varepsilon_i y=\varepsilon_i y\varepsilon_{i+1}\). Send vertex
    \(i\) to \(\varepsilon_i\) and the arrow \(i\to i+1\) to \(\varepsilon_i y\).
    Every path of length \(q\) maps to zero. This gives a homomorphism
    \(kQ_e/J_e^q\to k[P\rtimes C_e]\). Its image contains \(y\) and \(kC_e\),
    so it is surjective. Both algebras have dimension \(eq\), so it is an
    isomorphism. Since \(q\ge p>e\), equation~\eqref{eq:cycle-truncation}
    gives \(\st(k[P\rtimes C_e])\cong\Pc_e\).

    Every homomorphism \(P\rtimes C_e\to C_p\) kills \(C_e\).
    Its restriction to \(P\) factors through \(P/\Phi(P)\) and is invariant
    under \(C_e\). The action of \(C_e\) on this group of order \(p\) is
    nontrivial, so the restriction is trivial. Hence \(P\rtimes C_e\) is
    \(p\)-perfect. If \(e=1\), the group algebra \(kP\) is local and gives
    \(\Pc_1\) by Lemma~\ref{lem:star}.
    \end{proof}

    An orbit stabilizer with nontrivial \(p\)-part inherits the semidirect
    product structure of \(G/O_{p'}(G)\). Its group algebra therefore has
    the form given in Lemma~\ref{lem:semidirect-algebra}.

    \begin{definition}
    Let \(N\unlhd G\) and \(\theta\in\Irr(N)\). The \emph{inertia group}
    \(I_G(\theta)\) of \(\theta\) is the stabilizer of \(\theta\) under conjugation by \(G\).
    It contains \(N\). The quotient \(I_G(\theta)/N\) is the stabilizer of
    \(\theta\) for the induced action of \(G/N\).
    For a finite group \(D\), let \(\eta:D\times D\to k^\times\) be a
    normalized \(2\)-cocycle. The \emph{twisted group algebra} \(k_\eta D\)
    has basis \(\{u_d\mid d\in D\}\) with multiplication
    \(u_du_e=\eta(d,e)u_{de}\). Its isomorphism class depends only on the
    class of \(\eta\) in \(H^2(D,k^\times)\), with trivial action on \(k^\times\).
    \end{definition}

    \begin{lemma}\label{lem:orbit-algebra}
    	Let \(N\unlhd G\) be a \(p'\)-group and suppose that
    	\(H=G/N=\bar P\rtimes C_h\), where \(\bar P\) is a nontrivial
    	cyclic Sylow \(p\)-subgroup of \(H\) and \(C_h\) acts faithfully on
    	\(\bar P\).
    	For an \(H\)-orbit \(\omega\) on \(\Irr(N)\), choose
    	a representative \(\theta\) with stabilizer \(D\le H\), and
    	put \(U=D\cap\bar P\) and \(e=[D:U]\). Let \(f_\omega\) denote
    	the sum of the primitive central idempotents of \(kN\)
    	belonging to \(\omega\). Then \(kGf_\omega\) is Morita
    	equivalent to \(k[U\rtimes C_e]\).
    If \(U\ne1\), then \(kGf_\omega\) is a single block contributing
    \(\Pc_e\), whereas if \(U=1\), then \(kGf_\omega\) is a product of \(e\)
    defect-zero blocks, each contributing \(\Pc_1\).
    \end{lemma}
    \begin{proof}
    Inner automorphisms of \(N\) fix its irreducible characters. Thus
    conjugation induces an action of \(H=G/N\) on \(\Irr(N)\).
    Since \(N\) is a \(p'\)-group, the correspondence on roots of unity
    of order prime to \(p\) identifies \(\Irr(N)\) with the isomorphism
    classes of simple \(kN\)-modules. This identification is \(H\)-equivariant.

    Fix an orbit \(\omega\) with stabilizer \(D\). The subgroup
    \(U=D\cap\bar P\) is the normal Sylow \(p\)-subgroup of \(D\). The image of \(D\)
    in \(C_h\) is cyclic of order \(e\). The Schur--Zassenhaus theorem
    therefore gives \(D=U\rtimes C_e\). Suppose \(U\ne1\). The complement
    maps injectively into \(C_h\), and conjugation by elements of \(\bar P\)
    acts trivially on \(\bar P\). Thus the complement acts faithfully on
    \(\bar P\). Since the kernel of \(\Aut(\bar P)\to\Aut(U)\) is a
    \(p\)-group, the complement also acts faithfully on \(U\).

    Let \(f_\theta\) be the primitive central idempotent of \(kN\) associated
    with \(\theta\). Its inertia group \(I\le G\) satisfies \(I/N=D\).
    The orbit idempotents \(f_\omega\) are central and pairwise orthogonal, and
    they sum to \(1\). The distinct \(G\)-conjugates of \(f_\theta\) sum to
    \(f_\omega\). Hence \(f_\theta\) is a full idempotent in \(kGf_\omega\).
    For \(g\notin I\), we have \(f_\theta g f_\theta=0\). Each \(g\in I\)
    commutes with \(f_\theta\). Thus the corner algebra is \(kIf_\theta\).

    Since \(N\) is a \(p'\)-group, every defect group in \(I\) intersects
    \(N\) trivially. Apply Fong--Reynolds reduction to the \(I\)-stable
    block \(f_\theta\) of \(kN\) \cite[Proposition~2.1]{KKL}.
    It gives a normalized \(2\)-cocycle \(\eta:D\times D\to k^\times\)
    such that
    	\[
    	kIf_\theta\cong kNf_\theta\otimes_k k_\eta D.
    	\]
    The algebra \(kNf_\theta\) is a full matrix algebra over \(k\), since
    \(N\) has order prime to \(p\) and \(k\) is algebraically closed.

    To show that \([\eta]\in H^2(D,k^\times)\) is trivial, we choose
    homogeneous units that satisfy the defining relations of \(D\).
    First suppose \(U\ne1\) and put \(q=|U|\). Choose a presentation
    	\[
    	D=\langle a,b\mid a^q=b^e=1,\;bab^{-1}=a^r\rangle.
    	\]
    Choose homogeneous units \(X,Y\in k_\eta D\) of degrees \(a,b\),
    respectively. Both \(X^q\) and \(Y^e\) are nonzero scalars. Since \(k\)
    is algebraically closed, we can rescale the units so that \(X^q=Y^e=1\).
    The elements \(YXY^{-1}\) and \(X^r\) have the same degree, so
    	\[
    	YXY^{-1}=\lambda X^r
    	\quad\text{for some }\lambda\in k^\times.
    	\]
    Taking \(q\)-th powers gives \(\lambda^q=1\). Since \(q\) is a power
    of \(p=\operatorname{char} k\), this forces \(\lambda=1\).
    Thus \(X\) and \(Y\) satisfy the defining relations of \(D\).
    They induce a homomorphism \(kD\to k_\eta D\). The elements \(X^iY^j\),
    with \(0\le i<q\) and \(0\le j<e\), have distinct degrees and are nonzero.
    They form a basis, so the homomorphism is an isomorphism. If \(U=1\),
    then \(D=C_e\). Rescaling a homogeneous generator \(Y\) to satisfy
    \(Y^e=1\) gives the same conclusion, also for \(D=1\). Hence \(kGf_\omega\)
    is Morita equivalent to \(kD\).

    For \(U\ne1\), Lemma~\ref{lem:semidirect-algebra} gives a single block
    with support \(\tau\)-tilting poset \(\Pc_e\). This includes \(e=1\).
    For \(U=1\), we have \(kD=kC_e\cong k^e\). Each factor has Cartan
    matrix \((1)\), so its corresponding block of \(kG\) has defect zero.
    Together these blocks contribute \(e\) copies of \(\Pc_1\).

    For the orbit \(\{1_N\}\), we have \(D=H\), \(U=\bar P\), and \(e=h\).
    Its algebra summand is isomorphic to \(kH\) by Lemma~\ref{lem:averaging}.
    This algebra is connected by Lemma~\ref{lem:semidirect-algebra} and
    contains the trivial module. Hence the summand is the principal block.
    \end{proof}

    Combining Theorem~\ref{thm:product-body} with Lemmas~\ref{lem:reduced-quotient}
    and~\ref{lem:orbit-algebra} gives the inertia-orbit criterion for
    \(p\)-solvable groups.

    \begin{theorem}\label{thm:orbit}
    	Let \(G\) be a finite \(p\)-perfect and \(p\)-solvable group, and
    	let \(d_1,\ldots,d_s\ge 1\) with \(m=\max_i d_i\ge 2\). Set
    	\(N=O_{p'}(G)\) and \(H=G/N\), choose \(P\in\Syl_p(G)\), and
    	let \(\bar P=PN/N\). Then \(\st(kG)\cong\prod_{i=1}^s\Pc_{d_i}\)
    	if and only if the following two conditions hold:
    	\begin{enumerate}[label=\textup{(\roman*)}]
    		\item \(H=\bar P\rtimes C_m\), where \(\bar P\cong C_{p^n}\) with
    		\(n\ge 1\) and \(C_m\) acts faithfully on \(\bar P\).
    		\item For each \(H\)-orbit \(\omega\) on \(\Irr(N)\), choose a
    		representative with stabilizer \(D_\omega\le H\), and set
    		\(U_\omega=D_\omega\cap\bar P\) and
    		\(e_\omega=[D_\omega:U_\omega]\).
    		Record a single copy of \(e_\omega\) if \(U_\omega\ne 1\), and record
    		\(e_\omega\) copies of \(1\) if \(U_\omega=1\).
    		The resulting multiset over all \(H\)-orbits equals
    		\(\mset{d_1,\ldots,d_s}\).
    	\end{enumerate}
    	Moreover, the orbit of \(1_N\) contributes the principal factor \(\Pc_m\).
    \end{theorem}
    \begin{proof}
    \((\Rightarrow)\) Suppose that \(\st(kG)\cong\prod_{i=1}^s\Pc_{d_i}\).
    By Theorem~\ref{thm:product-body}, \(P\) is nontrivial and cyclic, and
    \(\ell(B_0(G))=m\). Lemma~\ref{lem:reduced-quotient} now gives the
    faithful action and the decomposition \(H=\bar P\rtimes C_m\) in \textup{(i)}.

    To obtain \textup{(ii)}, use the orbit idempotents \(f_\omega\). They are central
    and pairwise orthogonal, and they sum to \(1\). Lemma~\ref{lem:orbit-algebra}
    computes the factors contributed by the summands \(kGf_\omega\).
    Lemma~\ref{lem:factors} identifies the resulting multiset with
    \(\mset{d_1,\ldots,d_s}\).

    \((\Leftarrow)\) Assume \textup{(i)} and \textup{(ii)}.
    Lemma~\ref{lem:orbit-algebra} gives the factors of each summand
    \(kGf_\omega\). The block decomposition \eqref{eq:product} then gives
    \(\st(kG)\cong\prod_{i=1}^s\Pc_{d_i}\).
    The summand attached to the orbit of \(1_N\) is the principal block.
    Its poset is \(\Pc_m\).
    \end{proof}

    \section{Realizations for one and two factors}\label{sec:small-products}

    In this section, we classify the finite \(p\)-perfect groups \(G\)
    for which \(\st(kG)\) is isomorphic to \(\Pc_m\) or to
    \(\Pc_m\times\Pc_d\), where \(m\ge2\) and \(1\le d\le m\).
    We illustrate both classifications with examples and Hasse diagrams.

    \subsection{One-factor realizations}

    \begin{lemma}
    \label{lem:few-real-brauer}
    Let \(p\) be an odd prime and let \(K\) be a finite group.
    If \(kK\) has at most two isomorphism classes of self-dual simple
    modules, then \(K\) is solvable.
    \end{lemma}
    \begin{proof}
    Let \(S\) be a simple \(kK\)-module. The fixed-point space \(S^{O_p(K)}\)
    is nonzero because a \(p\)-group has only the trivial simple module in
    characteristic \(p\). Normality of \(O_p(K)\) makes this space a
    \(kK\)-submodule, so \(S^{O_p(K)}=S\). Inflation from \(K/O_p(K)\)
    therefore identifies the simple modules and commutes with contragredient
    duality. The subgroup \(O_p(K)\) is solvable. We may pass to the quotient
    and assume \(O_p(K)=1\).

    On \(p\)-regular elements, contragredient duality inverts eigenvalues
    and therefore complex-conjugates Brauer characters. Consider the linear
    map \(f(g)\mapsto f(g^{-1})\) on class functions on the \(p\)-regular
    elements. It permutes the class-indicator basis. It also permutes the
    basis of irreducible Brauer characters. Computing its trace in these
    two bases shows that the number of inverse-stable \(p\)-regular classes
    equals the number of self-dual simple modules.

    If only the trivial module is self-dual, there is just one inverse-stable
    \(p\)-regular class. An involution would give a second such class, so
    \(K\) has odd order. Theorem~\ref{thm:odd-order} gives solvability.
    If two simple modules are self-dual, there are exactly two real-valued
    irreducible \(p\)-Brauer characters. By Theorem~\ref{thm:two-real-brauer},
    \(K\) has a normal Sylow \(2\)-subgroup. The quotient has odd order
    and is solvable by Theorem~\ref{thm:odd-order}. Hence \(K\) is solvable.
    \end{proof}

    \begin{corollary}[One-factor realizations]\label{cor:single}
    	Let \(G\) be a finite \(p\)-perfect group and let \(m\ge 2\).
    	Then \(\st(kG)\cong\Pc_m\) if and only if \(m\mid p-1\) and
    	\(G\cong C_{p^n}\rtimes C_m\) for some \(n\ge 1\), with faithful
    	action of \(C_m\) on \(C_{p^n}\).
    	In this case, \(kG\cong kQ_m/J_m^{p^n}\).
    \end{corollary}
    \begin{proof}
    \((\Rightarrow)\) Suppose \(\st(kG)\cong\Pc_m\). Theorem~\ref{thm:product-body} gives
    \(kG=B_0(G)\) and \(m\mid p-1\). The Sylow \(p\)-subgroups of \(G\)
    are nontrivial and cyclic. Since \(m\ge2\), the prime \(p\) is odd.
    By Lemmas~\ref{lem:cycle-quiver} and~\ref{lem:cycle-duality},
    contragredient duality acts on the vertices of \(Q_m\) by \(i\mapsto-i\).
    This permutation has at most two fixed vertices. Thus there are at most
    two self-dual simple modules. Lemma~\ref{lem:few-real-brauer} implies
    that \(G\) is solvable.

    	If \(N=O_{p'}(G)\ne1\), the averaging idempotent \(f_N\) in
    	Lemma~\ref{lem:averaging} would give a nontrivial central idempotent
    	of \(kG=B_0(G)\). Thus \(N=1\), and Lemma~\ref{lem:reduced-quotient}
    	gives \(G\cong C_{p^n}\rtimes C_m\) with faithful action.

    \((\Leftarrow)\) Let \(G\cong C_{p^n}\rtimes C_m\) with \(m\mid p-1\) and
    with \(C_m\) acting faithfully on \(C_{p^n}\).
    Lemma~\ref{lem:semidirect-algebra} shows that \(G\) is \(p\)-perfect.
    It also gives
    	\[
    	kG\cong kQ_m/J_m^{p^n},
    	\qquad \st(kG)\cong\Pc_m. \qedhere
    	\]
    \end{proof}

    \begin{remark}
    For \(m=2\), the faithful action is inversion. The resulting groups
    are dihedral of order \(2p^n\) \cite[Theorem~7(1)]{AiharaSakurai}.
    For fixed \(p\) and \(m\) with \(m\mid p-1\), every \(n\ge1\) gives
    the same support \(\tau\)-tilting poset. For fixed \(n\), the faithful
    action is unique up to a choice of generator of \(C_m\).
    Indeed, \(\Aut(C_{p^n})\) contains a unique subgroup of order \(m\).
    \end{remark}

    \begin{example}[\(\Pc_2\) and \(\Pc_3\)]\label{ex:small-cycles}
    In characteristic \(3\), take \(S_3=C_3\rtimes C_2\), where \(C_2\)
    acts by inversion. The abelianization of \(S_3\) has order \(2\), so
    \(S_3\) is \(3\)-perfect. Corollary~\ref{cor:single} gives
    	\[
    	kS_3\cong kQ_2/J_2^3,\qquad
    	\st(kS_3)\cong\Pc_2.
    	\]
    	The Hasse diagram of \(\Pc_2\) is a hexagon \cite[Theorem~7(1)]{AiharaSakurai}.

    The smallest prime satisfying \(3\mid p-1\) is \(7\).
    Take \(G=C_7\rtimes C_3\), with generators \(x\in C_7\) and \(c\in C_3\)
    satisfying \(cxc^{-1}=x^2\). The action is faithful because \(2\)
    has order \(3\) modulo \(7\). Lemma~\ref{lem:semidirect-algebra} gives
    	\[
    	kG\cong kQ_3/J_3^7,\qquad
    	\st(kG)\cong\Pc_3
    	\]
    in characteristic \(7\). The algebra of the three-edge Brauer star
    has \(\binom{6}{3}=20\) basic two-term tilting complexes up to isomorphism
    \cite[Theorem~1.1(2)]{AokiCount}. Thus \(\lvert\Pc_3\rvert=20\).

    The partial order increases upward in the diagrams. Number the simple
    modules along the arrows of \(Q_d\). A label \(a_1\cdots a_d\) represents
    a torsion class over \(kQ_d/J_d^d\). Its entry \(a_i\) is the maximal
    length of an indecomposable module in this class with top \(S_i\).
    Set \(a_i=0\) if the class contains no such module. For the computation
    of \(\Pc_3\), see \cite[Example~2.10]{AdachiNakayama}.

\bigskip

    	\begin{center}
    		\begin{tabular}{@{}c@{\hspace{24mm}}c@{}}
    			\(\displaystyle S_3 \xmapsto{\operatorname{char} k=3} \Pc_2\)
    			& \(\displaystyle C_7\rtimes C_3
    			\xmapsto{\operatorname{char} k=7} \Pc_3\) \\[5pt]
    			\begin{tikzpicture}[hasse diagram, x=11mm]
    				\foreach \state/\xpos/\level in {
    					00/0/0, 10/-1/1, 01/1/1, 20/-1/2, 02/1/2, 22/0/3%
    				} {
    					\node[hasse vertex] (v\state) at (\xpos,\level) {$\state$};
    				}
    				\foreach \lowerstate/\upperstate in {
    					00/10, 00/01, 10/20, 01/02, 20/22, 02/22%
    				} {
    					\draw[hasse cover] (v\lowerstate) -- (v\upperstate);
    				}
    			\end{tikzpicture}
    			&
    			\begin{tikzpicture}[hasse diagram, x=10mm]
    				\foreach \state/\xpos/\level in {
    					000/0/0,
    					001/-1.45/1, 100/0/1, 010/1.45/1,
    					002/-2.30/2, 020/.90/2, 200/2.35/2,
    					003/-3.45/3, 102/-2.00/3, 021/-.55/3,
    					030/.90/3, 300/2.35/3, 210/3.80/3,
    					103/-2.00/4, 031/-.55/4, 310/2.65/4,
    					033/-1.15/5, 303/.30/5, 330/1.75/5,
    					333/.30/6%
    				} {
    					\node[hasse vertex] (v\state) at (\xpos,\level) {$\state$};
    				}
    				\foreach \lowerstate/\upperstate in {
    					000/001, 000/100, 000/010,
    					001/002, 001/021, 100/200, 100/102, 010/020,
    					002/003, 002/102, 020/021, 020/030, 200/210, 200/300,
    					003/103, 102/103, 021/031, 030/031, 030/330,
    					300/310, 300/303, 210/310,
    					103/303, 031/033, 310/330,
    					033/333, 303/333, 330/333%
    				} {
    					\draw[hasse cover] (v\lowerstate) -- (v\upperstate);
    				}
    				\draw[hasse cover] (v003.north)
    				.. controls (-3.10,4.05) and (-2.40,4.80) .. (v033.west);
    				\draw[hasse cover] (v010.east)
    				.. controls (3.00,1.36) and (3.46,2.00) .. (v210.south);
    			\end{tikzpicture}
    		\end{tabular}
    	\end{center}
    \end{example}

\bigskip

    \subsection{Two-factor realizations}

    \begin{lemma}\label{lem:one-orbit}
    Let \(G,N,H\) be as in Lemma~\ref{lem:orbit-algebra}, with \(h=m\ge2\).
    Assume that \(\Irr(N)\setminus\{1_N\}\) is a single nonempty
    \(H\)-orbit. Choose a character in this orbit with stabilizer
    \(D\le H\), and put \(U=D\cap\bar P\) and \(e=[D:U]\).
    Then the following statements hold.
    \begin{enumerate}[label=\textup{(\roman*)}]
      \item \(N\) is elementary abelian of order \(\ell^r\) for some
            prime \(\ell\ne p\) and some integer \(r\ge1\).

      \item If \(U=\bar P\), then a Sylow \(p\)-subgroup of \(G\)
            centralizes \(N\), and \(\ell^r-1=m/e\). The action of \(C_m\)
            on \(N\) factors through its quotient of order \(m/e\), which
            acts regularly on \(N\setminus\{1\}\).

      \item If \(U<\bar P\), then \(e=m\), \(N\cong C_2^m\), and
            \[
              [\bar P:U]=p=2^m-1.
            \]
    \end{enumerate}
    \end{lemma}

    \begin{proof}
    \textup{(i)} Transitivity gives all nontrivial irreducible characters
    of \(N\) the same degree \(b\). The character-degree formula gives
    \(|N|=1+(|\Irr(N)|-1)b^2\). Since \(b\mid |N|\), we get \(b=1\).
    Hence \(N\) is abelian. Transitivity also gives all its nontrivial linear
    characters the same order. A nontrivial character of prime order exists,
    so this common order is a prime \(\ell\). Thus the character group and its
    dual \(N\) are elementary abelian of order \(\ell^r\) for some \(r\ge1\).
    Since \(N\) is a \(p'\)-group, \(\ell\ne p\). This proves \textup{(i)}.

    Regard \(V=\Irr(N)\) as an \(\F_\ell\)-vector space. The stabilizers in
    \(\bar P\) of the nonzero vectors are \(H\)-conjugate. They all coincide
    with \(U\), since each subgroup of the normal cyclic group \(\bar P\) is
    characteristic in \(\bar P\). Thus \(U\) acts trivially on \(V\), and
    \(\bar P/U\) acts freely on \(V\setminus\{0\}\).

    \textup{(ii)} Suppose \(U=\bar P\). The cyclic group \(C_m\) acts
    transitively on \(V\setminus\{0\}\). Its point stabilizers all equal the
    kernel, which has order \(e\). Hence \(\ell^r-1=m/e\).
    For an invertible linear map \(T\), the maps \(T-1\) and
    \((T^{-1})^{\mathsf T}-1\) have the same rank. Each element therefore
    has fixed spaces of the same dimension on \(V\) and its dual \(N\).
    It follows that the quotient of \(C_m\) of order \(m/e\) also acts
    regularly on \(N\setminus\{1\}\). The action of \(\bar P\) on \(V\)
    is trivial. Since the linear characters separate the elements of \(N\),
    a Sylow \(p\)-subgroup of \(G\) centralizes \(N\). This proves \textup{(ii)}.

    \textup{(iii)} Suppose \(U<\bar P\). Extend scalars on \(V\) to
    \(\overline{\F}_\ell\). The cyclic \(p\)-group \(\bar P/U\) acts
    semisimply. Its fixed space is zero, so no trivial weight occurs.
    The kernel of reduction modulo \(p\) in \(\Aut(\bar P)\) is a \(p\)-group.
    Hence each nonidentity element of \(C_m\) acts on \(\bar P\) by an
    exponent incongruent to \(1\) modulo \(p\). In particular, \(p\) is odd.
    This exponent fixes no nontrivial weight of \(\bar P/U\). The occurring
    weight spaces therefore fall into orbits of length \(m\). Spaces in each
    orbit have equal dimensions, so \(m\mid r\).

    Choose a generator \(c\) of \(C_m\) and a nonzero vector \(w\) in a
    weight space. The sum \(w+cw+\cdots+c^{m-1}w\) is fixed by \(c\).
    It is nonzero because its terms belong to distinct weight spaces.
    The fixed-space dimension is unchanged by scalar extension. Thus \(C_m\)
    fixes a nonzero vector of \(V\). Its stabilizer maps onto \(C_m\), and
    transitivity gives \(e=m\) for every stabilizer on this orbit. Hence
    	\[
    	\ell^r-1=[\bar P:U]=p^j
    	\qquad (j\ge 1).
    	\]
    Since \(p\) is odd, \(\ell=2\). Since \(r\ge m\ge2\), we have
    \(p^j\equiv-1\pmod4\), so \(j\) is odd. If \(j>1\), the integer
    \((p^j+1)/(p+1)\) is odd and greater than one. This is impossible since
    \(p^j+1=2^r\). Thus \(j=1\). The primality of \(p=2^r-1\) forces \(r\)
    to be prime. As \(m\mid r\) and \(m\ge2\), we get \(m=r\).
    This proves \textup{(iii)}.
    \end{proof}

    \medskip

    \begin{corollary}[Two-factor realizations]\label{cor:two}
    	Let \(G\) be a finite \(p\)-perfect group and let \(1\le d\le m\)
    	with \(m\ge 2\). Then \(\st(kG)\cong\Pc_m\times\Pc_d\) if and only
    	if \(m\mid p-1\) and one of the following holds:

    \smallskip

    	\begin{enumerate}[label=\textup{(\alph*)}]
    		\item \(d<m\), \(d\mid m\), and
    		\[
    		G\cong (C_{p^n}\times(\F_{\ell^r},+))\rtimes C_m,
    		\qquad n,r\ge 1,\quad \ell^r=1+m/d,
    		\]
            where \(\ell\ne p\) is prime. The complement \(C_m\) acts faithfully on
    		\(C_{p^n}\) and, through its quotient of order \(m/d\), regularly
    		on the nonzero vectors of \(\F_{\ell^r}\).
    		\item \(d=m\) and \(G\cong C_{p^n}\rtimes L\), with \(n\ge 1\)
            and \(L\cong C_m\times C_2\) or \(C_{2m}\). The action of \(L\) on
    		\(C_{p^n}\) has kernel of order \(2\) and induces a faithful action
    		of its quotient \(C_m\).
    		\item \(d=m\), \(p=2^m-1\) is prime, and
    		\(G\cong N\rtimes(C_{p^n}\rtimes C_m)\) with \(N=C_2^m\)
            and \(n\ge2\). The action of \(C_{p^n}\) on \(N\) factors
    		through \(C_p\) and is transitive on the nonzero vectors, and
    		the internal action of \(C_m\) on \(C_{p^n}\) is faithful.
    		(Such groups arise from the semilinear action on \(\F_{2^m}\).)
    		\item \((G,p,m,d)=(A_5,5,2,1)\).
    	\end{enumerate}
    \end{corollary}

    \medskip

    \begin{proof}
    \((\Rightarrow)\) Suppose \(\st(kG)\cong\Pc_m\times\Pc_d\).
    If \(G\) is not \(p\)-solvable, then Proposition~\ref{prop:two-nonsolvable}
    gives \(G\cong A_5\) and \((p,m,d)=(5,2,1)\), which is case~\textup{(d)}.

    Assume now that \(G\) is \(p\)-solvable.
    Put \(N=O_{p'}(G)\) and \(H=G/N\). Let \(\bar P\) be the image in \(H\)
    of \(P\in\Syl_p(G)\). By Theorem~\ref{thm:orbit},
    \(H=\bar P\rtimes C_m\), where \(\bar P\) is nontrivial and cyclic.
    The faithful action of \(C_m\) on \(\bar P\) gives \(m\mid p-1\).
    The trivial orbit contributes \(\Pc_m\). Each other orbit contributes
    at least one factor, so \(\Irr(N)\setminus\{1_N\}\) is a single nonempty
    orbit. Write \(U,e\) for its stabilizer data. If \(U\ne1\), this orbit
    contributes \(\Pc_e\), so \(e=d\). If \(U=1\), it contributes \(e\)
    copies of \(\Pc_1\), so \(e=d=1\). Thus \(d=e\mid m\), and \(U\ne1\)
    whenever \(d\ge2\).

    \textup{(a)} Suppose \(d<m\). By Lemma~\ref{lem:one-orbit},
    \(N\cong C_\ell^r\), \(|N|-1=m/d\), and \(U=\bar P\).
    The group \(P\) centralizes \(N\), so \(N\times P\) is the preimage
    of \(\bar P\) in \(G\). Its unique Sylow \(p\)-subgroup \(P\) is
    characteristic in \(N\times P\) and therefore normal in \(G\).
    Choose a complement \(L\) to \(P\) by the Schur--Zassenhaus theorem.
    The product \(NL\) is a \(p'\)-subgroup containing the Hall \(p'\)-subgroup
    \(L\). Hence \(N\le L\) and \(L/N\cong C_m\).
    Choose \(c\in L\) mapping to a generator of \(L/N\). The element
    \(c^m\) belongs to \(N\) and is fixed by conjugation by \(c\).
    The automorphism of \(N\) induced by \(c\) generates the group of
    order \(m/d>1\) acting regularly on \(N\setminus\{1\}\).
    Its only fixed element in \(N\) is the identity. Hence \(c^m=1\).
    It follows that \(c\) has order \(m\) and \(L=N\rtimes\langle c\rangle\).
    This gives the structure in \textup{(a)}, also when \(\ell\mid d\).

    \textup{(b)} Suppose \(d=m\) and \(U=\bar P\). We have \(e=m\), so
    Lemma~\ref{lem:one-orbit} gives \(|N|=2\). Hence \(N\) is central.
    As in \textup{(a)}, \(P\unlhd G\) and \(G=P\rtimes L\), where
    \(N\le L\) and \(L/N\cong C_m\). Choose \(c\in L\) lifting a generator
    of \(L/N\). Then \(L=\langle c,N\rangle\). If \(c^m=1\), we get
    \(L\cong C_m\times C_2\). If \(c^m\ne1\), the element \(c^m\)
    generates \(N\), so \(c\) has order \(2m\) and \(L\cong C_{2m}\).
    In either case the kernel of the action on \(P\) is \(N\), giving
    case~\textup{(b)}.

    \textup{(c)} Suppose \(d=m\) and \(U<\bar P\). By Lemma~\ref{lem:one-orbit},
    \(|N|=2^m\) and \([\bar P:U]=p=2^m-1\). Write \(|P|=p^n\).
    Since \(U\ne1\), we have \(n\ge2\). The group \(\bar P/U\) acts regularly
    on the nontrivial characters of \(N\). The fixed-space calculation in
    Lemma~\ref{lem:one-orbit} shows that it also acts regularly on
    \(N\setminus\{1\}\).
    Let \(K\) be the preimage of \(\bar P\) in \(G\). Then \(K=N\rtimes P\).
    The Frattini argument gives \(G=KN_G(P)=NN_G(P)\).
    An element of \(N\cap N_G(P)\) acts trivially on \(P\) modulo \(N\).
    Since \(P\cap N=1\), it centralizes \(P\). Thus
    \(N\cap N_G(P)=C_N(P)=1\). It follows that \(N_G(P)\cong H\) and
    \(G=N\rtimes H\), giving case~\textup{(c)}.

    \smallskip

    \((\Leftarrow)\) We verify each of the four cases.

    \textup{(a)} Let \(G\) have the stated semidirect product structure and actions. Such actions
    exist since \(m\mid p-1\) and the multiplicative group of \(\F_{\ell^r}\)
    has order \(m/d\). Set \(N=(\F_{\ell^r},+)\). The quotient
    \(H=G/N\cong C_{p^n}\rtimes C_m\) is \(p\)-perfect by
    Lemma~\ref{lem:semidirect-algebra}. Every homomorphism \(G\to C_p\)
    kills \(N\), so \(G\) is \(p\)-perfect. Any normal \(p'\)-subgroup of
    \(H\) centralizes its normal Sylow \(p\)-subgroup \(\bar P\).
    Faithfulness gives \(C_H(\bar P)=\bar P\). Hence \(O_{p'}(H)=1\) and
    \(N=O_{p'}(G)\). On \(\Irr(N)\), the two orbits are \(\{1_N\}\) and
    the set of nontrivial characters. The latter has \(U=\bar P\) and \(e=d\)
    by the dual action. Theorem~\ref{thm:orbit} gives
    \(\st(kG)\cong\Pc_m\times\Pc_d\).

    \textup{(b)} Let \(N\) be the kernel of the action of \(L\) on \(C_{p^n}\).
    The same quotient argument as in \textup{(a)} gives \(N=O_{p'}(G)\)
    and shows that \(G\) is \(p\)-perfect. Both characters of \(N\) are
    fixed by \(H\). Each contributes a factor \(\Pc_m\) by
    Theorem~\ref{thm:orbit}.

    \textup{(c)} Let \(H=C_{p^n}\rtimes C_m\) act on \(N\) as stated. Again \(H\) is \(p\)-perfect
    and \(O_{p'}(H)=1\), so \(G\) is \(p\)-perfect and \(N=O_{p'}(G)\).
    The quotient of \(C_{p^n}\) of order \(p\) acts regularly on the nonzero
    vectors of \(N\) and on its nontrivial characters. A stabilizer in \(H\)
    of a nontrivial character has order \(|H|/p=p^{n-1}m\). Its Sylow
    \(p\)-subgroup is \(U=C_{p^{n-1}}\ne1\), and \(e=m\).
    Theorem~\ref{thm:orbit} therefore gives \(\st(kG)\cong\Pc_m^2\).

    To construct such an action, take \(N=(\F_{2^m},+)\). Let a generator of
    \(C_{p^n}\) act by multiplication by a generator of \(\F_{2^m}^\times\).
    Let a generator of \(C_m\) act by the Frobenius map \(x\mapsto x^2\).
    Conjugation by Frobenius induces the exponent \(2\) on the multiplicative
    action. Its order modulo \(p\) is \(m\), since \(0<2^j-1<p\) for
    \(0<j<m\). Lift this exponent to the subgroup of order \(p-1\) in
    \((\Z/p^n\Z)^\times\). Its lift has order \(m\) and defines the required
    compatible action on \(C_{p^n}\).

    \textup{(d)} Example~\ref{ex:A5} gives \(\st(kA_5)\cong\Pc_2\times\Pc_1\) in
    characteristic \(5\).
    \end{proof}
    In Corollary~\ref{cor:two} \textup{(b)}, the two complement groups
    \(C_m\times C_2\) and \(C_{2m}\) are isomorphic when \(m\) is odd.

    \newcommand{\DrawAfiveHasse}[2]{
    	\begin{tikzpicture}[hasse diagram, x=9mm]
    		\foreach \bits/\xshiftbits/\yshiftbits in {#1} {
    			\foreach \state/\xpos/\level in {
    				00/0/0, 10/-1/1, 01/1/1, 20/-1/2, 02/1/2, 22/0/3%
    			} {
    				\node[hasse vertex] (v\state-\bits)
    				at ({\xpos+\xshiftbits},{\level+\yshiftbits}) {$\state_{\bits}$};
    			}
    			\foreach \lowerstate/\upperstate in {
    				00/10, 00/01, 10/20, 01/02, 20/22, 02/22%
    			} {
    				\draw[hasse cover] (v\lowerstate-\bits) -- (v\upperstate-\bits);
    			}
    		}
    		\foreach \lowerbits/\upperbits in {#2} {
    			\foreach \state in {00, 10, 01, 20, 02, 22} {
    				\draw[hasse defect cover] (v\state-\lowerbits) -- (v\state-\upperbits);
    			}
    		}
    	\end{tikzpicture}
    }

    \Needspace{28\baselineskip}
    \begin{example}[\(A_5\) in characteristics \(3\) and \(5\)]\label{ex:A5}
    Let \(p=3\) or \(5\), and choose \(P\in\Syl_p(A_5)\). The centralizer
    of a \(p\)-cycle in \(A_5\) is \(P\), of order \(p\).
    There are \(20\) elements of order \(3\) and \(24\) of order \(5\).
    Hence \(A_5\) has \(10\) Sylow \(3\)-subgroups and \(6\) Sylow
    \(5\)-subgroups. In both cases \([N_{A_5}(P):C_{A_5}(P)]=2\).
    Thus the principal block has two simple modules by Lemma~\ref{lem:inertial}.
    Its two-edge Brauer tree is a star.

    In characteristic \(5\), the ordinary irreducible character of degree \(5\)
    gives a defect-zero block. In characteristic \(3\), the two ordinary
    irreducible characters of degree \(3\) give two defect-zero blocks
    \cite[table \texttt{A5}]{CTblLib}. The group \(A_5\) has three \(5\)-regular
    conjugacy classes and four \(3\)-regular conjugacy classes. Thus the listed
    blocks and the principal block account for every simple module. Since
    \(A_5\) is perfect, Theorem~\ref{thm:product-body} gives
    		\[
    		\begin{array}{c|c|c}
    			p & \text{Multiset of simple-module counts} & \st(kA_5)\\ \hline
    			3 & \mset{2,1,1} & \Pc_2\times\two^2\\
    			5 & \mset{2,1}   & \Pc_2\times\two
    		\end{array}
    		\]
    \medskip

    In each diagram, \(ab\) is the principal-block label from
    Example~\ref{ex:small-cycles}. Each subscript bit corresponds to one
    defect-zero block. Its values \(0\) and \(1\) denote the zero and full
    torsion classes of that block. A solid edge changes the principal-block
    coordinate. A dashed edge changes one subscript bit.
    \medskip
    		\begin{center}
    			\begin{tabular}{@{}c@{\hspace{20mm}}c@{}}
    				\(\displaystyle A_5 \xmapsto{\operatorname{char} k=3}
    				\Pc_2\times\two^2\)
    				& \(\displaystyle A_5 \xmapsto{\operatorname{char} k=5}
    				\Pc_2\times\two\) \\[6pt]
    				\DrawAfiveHasse{00/0/0, 01/3/1, 10/-3/1, 11/0/2}
    				{00/01, 00/10, 01/11, 10/11}
    				& \DrawAfiveHasse{0/-1.5/0, 1/1.5/1}{0/1}
    			\end{tabular}
    		\end{center}
    	\end{example}

    \medskip
    \begin{remark}[More than two factors]
    Theorem~\ref{thm:product-body} applies to any number of factors.
    For \(p\)-solvable groups, Theorem~\ref{thm:orbit} computes all factors
    from the character stabilizers. For example, take \(n=1\) in the
    semilinear construction of Corollary~\ref{cor:two}\textup{(c)}. The
    nontrivial orbit has \(U=1\) and \(e=m\). It contributes \(m\) copies
    of \(\Pc_1\). The trivial orbit contributes \(\Pc_m\), so
    \(\st(kG)\cong\Pc_m\times\Pc_1^{\,m}\). When \(m=2\) and \(p=3\),
    the group acts faithfully on the four points of \(\F_4\) by affine
    semilinear transformations. Its order is \(24\), so it is isomorphic to
    \(S_4\).
    \end{remark}

    \appendix
    \section{The non-\texorpdfstring{\(p\)}{p}-solvable two-factor case}
    \label{sec:classified-consequences}

    In this appendix, we classify the non-\(p\)-solvable two-factor realizations used in Corollary~\ref{cor:two}.

    \begin{lemma}\label{lem:almost}
    	Let \(G\) be a non-\(p\)-solvable group with a nontrivial cyclic
    	Sylow \(p\)-subgroup \(P\), and set \(N=O_{p'}(G)\) and
    	\(H=G/N\). Then \(H\) has a unique minimal nontrivial normal
    	subgroup \(S\), which satisfies
    	\[
    	S\le H\le\Aut(S),\qquad S\text{ nonabelian simple},
    	\qquad |S|_p=|H|_p=|G|_p.
    	\]
    \end{lemma}
    \begin{proof}
    Identify \(P\) with its image in \(H\), since \(N\) is a \(p'\)-group.
    The quotient \(H\) is non-\(p\)-solvable and satisfies \(O_{p'}(H)=1\).
    Suppose \(D=O_p(H)\ne1\). Lemma~\ref{lem:cyclic-centralizer} gives
    \(P\unlhd H\). Then \(H/P\) has \(p'\)-order, so \(H\) is \(p\)-solvable.
    This contradiction proves \(O_p(H)=1\).

    Each minimal nontrivial normal subgroup of \(H\) is a direct power of
    a simple group. Since \(O_p(H)=O_{p'}(H)=1\), the simple group is
    nonabelian and its order is divisible by \(p\). A direct power with two
    or more factors contains \(C_p\times C_p\), contrary to the cyclicity
    of \(P\). Also, distinct minimal normal subgroups centralize each other
    and have trivial intersection. Two such subgroups would again give
    \(C_p\times C_p\). Thus \(H\) has a unique minimal nontrivial normal
    subgroup \(S\), and \(S\) is nonabelian simple. The normal subgroup
    \(C_H(S)\) meets \(S\) trivially. If it were nontrivial, it would contain
    a minimal nontrivial normal subgroup of \(H\). Hence \(C_H(S)=1\).
    Conjugation embeds \(H\) into \(\Aut(S)\) and identifies \(S\) with
    \(\operatorname{Inn}(S)\).

    Put \(Q_0=P\cap S\) and \(M=SP\). Suppose \(Q_0<P\).
    The quotient \(M/S\cong P/Q_0\) is nontrivial and cyclic.
    Thus \(N_M(P)\) acts trivially on \(P/Q_0\). The kernel of
    \(\Aut(P)\to\Aut(P/Q_0)\) is a \(p\)-group, since its exponents are
    congruent to \(1\) modulo \(|P/Q_0|\). But \(N_M(P)/C_M(P)\) has
    \(p'\)-order, so \(N_M(P)=C_M(P)\). Burnside's normal \(p\)-complement
    theorem gives a normal \(p\)-complement in \(M\). Its intersection with
    \(S\) is a normal \(p\)-complement in \(S\). This contradicts the simplicity
    of \(S\), since \(p\mid |S|\) and \(S\) is nonabelian. Thus \(P\le S\),
    and \(|S|_p=|H|_p=|G|_p\). This reduction also appears in the proof of
    \cite[Theorem~2]{Kukharev}.
    \end{proof}

    \begin{proposition}\label{prop:two-nonsolvable}
    Let \(G\) be a finite \(p\)-perfect group that is not \(p\)-solvable,
    and let \(m,d\) be integers with \(m\ge2\) and \(1\le d\le m\).
    Then
    \[
      \st(kG)\cong\Pc_m\times\Pc_d
      \quad\Longleftrightarrow\quad
      G\cong A_5 \text{ and } (p,m,d)=(5,2,1).
    \]
    \end{proposition}

    \begin{proof}
    \((\Rightarrow)\) Suppose that \(\st(kG)\cong\Pc_m\times\Pc_d\), and choose
    \(P\in\Syl_p(G)\). By Theorem~\ref{thm:product-body}, \(p\) is odd,
    \(P\) is nontrivial and cyclic, and \(kG\) has exactly two blocks.
    The principal block has support \(\tau\)-tilting poset \(\Pc_m\),
    and its Brauer tree is a star.

    Put \(N=O_{p'}(G)\). If \(N\ne1\), the averaging idempotent of \(N\)
    identifies \(k[G/N]\) with a direct factor of \(kG\) having a nonzero
    complement, as in Lemma~\ref{lem:averaging}. Since \(kG\) has exactly
    two blocks, \(k[G/N]\) has only one block. This is its principal block,
    which is isomorphic to \(B_0(G)\). Hence
    \(\st(k[G/N])\cong\Pc_m\). The quotient \(G/N\) is \(p\)-perfect,
    so Corollary~\ref{cor:single} gives
    \(G/N\cong C_{p^n}\rtimes C_m\) for some \(n\ge1\).
    Thus \(G/N\) is \(p\)-solvable. Since \(N\) is a \(p'\)-group,
    \(G\) is also \(p\)-solvable, a contradiction. Therefore \(N=1\).

    By Lemma~\ref{lem:almost}, there is a nonabelian simple group \(S\)
    such that
    \[
      S\le G\le\Aut(S),\qquad P\le S,\qquad p\nmid [G:S].
    \]
    Since \(S\unlhd G\) has \(p'\)-index, the principal Brauer tree of
    \(S\) is also a star by \cite[Proposition~1(3)]{Kukharev}.

    For each \(G\)-orbit on \(\Bl_p(S)\), the sum of the corresponding
    block idempotents of \(kS\) is a nonzero central idempotent of \(kG\).
    The sums belonging to distinct orbits are orthogonal. Since \(kG\)
    has exactly two blocks, \(G\) has at most two orbits on \(\Bl_p(S)\).
    It follows that
    \[
      \bigl|\Aut(S)\backslash\Bl_p(S)\bigr|\le2.
    \]
    We apply the block-orbit bounds of Liu and Willems
    \cite[Propositions~4.1--4.4]{LiuWillems}. To account for the
    isomorphisms between families of simple groups, we treat alternating
    groups in \textup{(a)} and \(\mathrm{PSL}_2(8)\) at \(p=3\) in
    \textup{(c)}. For the remaining groups admitting a realization in
    defining characteristic \(p\), we use \textup{(d)}.

    \begin{enumerate}[label=\textup{(\alph*)}]
      \item \emph{Alternating groups.}
      By \cite[Proposition~4.1]{LiuWillems}, the possibilities for odd
      \(p\) are \(A_5,A_6,A_7\) at \(p=3\), and \(A_5\) at \(p=5\).
      Both \(A_6\) and \(A_7\) contain a subgroup \(C_3\times C_3\)
      generated by two disjoint \(3\)-cycles, so their Sylow
      \(3\)-subgroups are noncyclic.

      If \(S\cong A_5\), then \(G\cong A_5\) or \(S_5\). At \(p=3\),
      both groups have three blocks \cite[Section~5]{LiuWillems}.
      At \(p=5\), the group \(S_5\) has two ordinary irreducible
      characters of degree \(5\) \cite[table \texttt{A5.2}]{CTblLib}.
      Since \(|S_5|_5=5\), they give two distinct defect-zero blocks in
      addition to the principal block. Thus \(G\cong A_5\) at \(p=5\)
      is the only possibility in case \textup{(a)}.

      \item \emph{Sporadic groups.}
      By \cite[Proposition~4.4]{LiuWillems}, the only possibilities
      for odd \(p\) are \(M_{11}\) and \(\mathrm{Co}_3\) at \(p=3\).
      Their Sylow \(3\)-subgroups have orders \(9\) and \(3^7\),
      respectively. The element orders in \cite{ATLASonline} show that
      \(M_{11}\) has no element of order \(9\) and that
      \(\mathrm{Co}_3\) has no element of order \(3^7\).
      Neither Sylow \(3\)-subgroup is cyclic. This excludes case \textup{(b)}.

      \item \emph{Groups of Lie type in non-defining characteristic.}
      The odd-characteristic exceptions in
      \cite[Propositions~4.2 and~4.3]{LiuWillems} are
      \(\mathrm{PSL}_2(4)\cong A_5\) and \(\mathrm{PSL}_2(8)\),
      both at \(p=3\). Proposition~4.2 there also covers the Tits group.
      The case \(A_5\) at \(p=3\) was excluded in \textup{(a)}.
      If \(S\cong\mathrm{PSL}_2(8)\), then \(|\Out(S)|=3\).
      Since \(3\nmid[G:S]\), we have \(G=S\). This group has three
      ordinary irreducible characters of degree \(9=|S|_3\)
      \cite[table \texttt{L2(8)}]{CTblLib}, giving three distinct
      defect-zero blocks in addition to the principal block.

      We also verify the block-orbit bound directly for
      \(S=\mathrm{PSL}_2(27)\) at \(p=7\). In this case the strict
      inequality \((q-3)/4>2f\) used in the proof of
      \cite[Proposition~4.2]{LiuWillems} becomes an equality, since
      \(q=27=3^3\). Let \(B\) be a split Borel subgroup of \(S\) with
      torus \(T\cong C_{13}\), and inflate the characters of \(T\) to
      \(B\). The two \(B\)-double cosets in \(S\) have representatives
      \(1\) and a Weyl element \(w\), where
      \(B\cap wBw^{-1}=T\) and \(w\) acts on \(T\) by inversion.
      Hence Mackey's formula gives
      \[
        \bigl\langle\Ind_B^S\lambda,\Ind_B^S\nu\bigr\rangle
          =\delta_{\lambda,\nu}+\delta_{\lambda,\nu^{-1}}
          \qquad
          \bigl(\lambda,\nu\in\Irr(T)\setminus\{1_T\}\bigr).
      \]
      The twelve nontrivial characters of \(T\) form six inverse pairs.
      They therefore yield six distinct irreducible characters of degree
      \([S:B]=28\), as in \cite[Table~2]{DarafshehPournaki}.
      Since \(|S|_7=7\), these characters give six distinct defect-zero
      \(7\)-blocks. A diagonal outer automorphism can be represented by
      conjugation by a diagonal matrix that normalizes \(B\) and
      centralizes \(T\), so it fixes each of the six characters.
      The diagonal subgroup has index \(3\) in \(\Out(S)\)
      \cite[\(\mathrm{L}_2(27)\)]{ATLASonline}. Consequently, each of
      the six blocks has an \(\Aut(S)\)-orbit of size at most \(3\).
      They account for at least two orbits in addition to the principal
      block. This contradicts the bound of two orbits and completes the
      exclusions in case \textup{(c)}.

      \item \emph{Groups of Lie type in defining characteristic.}
      Suppose that \(S\) is of Lie type in characteristic \(p\).
      Passing to a simply connected cover where appropriate preserves
      the Sylow \(p\)-subgroup, since the central kernel has
      \(p'\)-order. By \cite[Section~2.1 and Proposition~2.2(a)]
      {KoshitaniMuller}, cyclicity leaves only
      \(S\cong\mathrm{PSL}_2(p)\) and the exceptional case
      \({}^2G_2(3)'\cong\mathrm{PSL}_2(8)\) at \(p=3\).
      The latter was excluded in \textup{(c)}. If
      \(S\cong\mathrm{PSL}_2(p)\), then \(p\ge5\) by simplicity.
      Its principal Brauer tree is a line with \((p-1)/2\) edges
      \cite[proof of Proposition~6]{Kukharev}. Since it is also a star,
      \((p-1)/2\le2\), and hence \(p=5\). Now
      \(S\cong\mathrm{PSL}_2(5)\cong A_5\). By \textup{(a)}, the only
      possibility is \(G\cong A_5\). This completes case \textup{(d)}.
    \end{enumerate}

    Taken together, cases~\textup{(a)}--\textup{(d)} leave \(G\cong A_5\)
    in characteristic \(5\) as the only non-\(p\)-solvable possibility
    under the two-factor hypothesis. By Example~\ref{ex:A5}, the two blocks
    have \(2\) and \(1\) simple modules, respectively.
    Theorem~\ref{thm:product-body} and \(d\le m\) therefore give
    \((m,d)=(2,1)\).

    \((\Leftarrow)\) The group \(A_5\) is \(5\)-perfect and is not \(5\)-solvable.
    Example~\ref{ex:A5} gives
    \(\st(kA_5)\cong\Pc_2\times\Pc_1\) in characteristic \(5\).
    \end{proof}

    \section*{Declaration of generative AI and AI-assisted technologies
    in the manuscript preparation process}

    The authors used ChatGPT (OpenAI, GPT-6) to help draft and revise the
    exposition and locate relevant references. In the proof of
    Proposition~\ref{prop:two-nonsolvable} in the appendix, the tool helped
    the authors organize the candidate finite simple groups by family and
    work through the exclusions using the structure of Sylow \(p\)-subgroups,
    the number of \(p\)-blocks and their automorphism orbits, and the shape
    of the principal Brauer tree. The authors reviewed and edited the
    resulting material and take full responsibility for the article.
    
    \end{document}